\newif\ifims
\IfFileExists{imsart.cls}{\imstrue}{\imsfalse}
\ifims
  \documentclass[aoas]{imsart}
\else
  \documentclass[11pt]{article}
\fi
\makeatletter 
\ifims\else
  \usepackage[a4paper,margin=1.1in]{geometry}
  \usepackage{mathptmx}
  \newenvironment{frontmatter}{}{}
  \newenvironment{aug}{}{\maketitle}

\gdef\@author{}
\renewcommand{\author}[2][]{%
  \ifx\@author\@empty
    \gdef\@author{\def\@curlab{#1}#2\thanks{\csname af@#1\endcsname, \texttt{\csname em@#1\endcsname}}}%
  \else
    \g@addto@macro\@author{\and\def\@curlab{#1}#2\thanks{\csname af@#1\endcsname, \texttt{\csname em@#1\endcsname}}}%
  \fi
}
\newcommand{\ead}[2][]{\expandafter\gdef\csname em@\@curlab\endcsname{#2}}
\newcommand{\address}[2][]{\expandafter\gdef\csname af@#1\endcsname{#2}}

\newcommand{\printead}[2][]{}
  \newcommand{\fnms}[1]{#1}\newcommand{\snm}[1]{#1}
  \newcommand{\runtitle}[1]{}\date{\today}
  \newenvironment{keyword}[1][]{\par\smallskip\noindent\textit{\ifx\relax#1\relax Keywords\else MSC2020\fi:}\ }{\par}
  \newcommand{\kwd}[2][]{#1#2\ }
  \let\startlocaldefs\relax\let\endlocaldefs\relax
\fi
\makeatother
\renewcommand{\today}{\number\day\space\ifcase\month\or January\or February\or March\or April\or May\or June\or July\or August\or September\or October\or November\or December\fi\space\number\year}
\RequirePackage{amsthm,amsmath,amssymb,mathtools,bm}
\makeatletter\@ifpackageloaded{natbib}{\setcitestyle{authoryear,round}}{\RequirePackage[authoryear,round]{natbib}}\makeatother
\RequirePackage[colorlinks,citecolor=blue,urlcolor=blue,linkcolor=blue]{hyperref}
\RequirePackage{booktabs}
\RequirePackage{longtable}
\RequirePackage{enumitem}
\RequirePackage{graphicx}
\graphicspath{{./}}
\RequirePackage{xcolor}
\RequirePackage[ruled,vlined,linesnumbered]{algorithm2e}

\startlocaldefs
\newcommand{\chg}[1]{{\bfseries\boldmath #1}}
\newcommand{\keepbold}[1]{{\bfseries\boldmath #1}}

\newcommand{\safeincludegraphics}[2][]{\IfFileExists{#2}{\includegraphics[#1]{#2}}{\fbox{\parbox{0.8\textwidth}{\centering Figure file \texttt{\detokenize{#2}} is not included in this source bundle.}}}}

\newcommand{\R}{\mathbb{R}}
\newcommand{\one}{1_n}
\newcommand{\ip}[2]{\left\langle #1,#2\right\rangle}
\newcommand{\C}{\mathcal C}
\newcommand{\tr}{\operatorname{tr}}
\newcommand{\sgn}{\operatorname{sgn}}
\newcommand{\arccosh}{\operatorname{arccosh}}
\newcommand{\Sk}{S_\kappa}
\newcommand{\Skinv}{S_\kappa^{-1}}
\newcommand{\Ck}{C_\kappa}
\newcommand{\Kk}{K_\kappa}
\newcommand{\Gk}{G_\kappa}

\newtheorem{theorem}{Theorem}
\newtheorem{proposition}[theorem]{Proposition}
\newtheorem{lemma}[theorem]{Lemma}
\newtheorem{corollary}[theorem]{Corollary}
\theoremstyle{remark}
\newtheorem{definition}[theorem]{Definition}
\newtheorem{remark}[theorem]{Remark}

\endlocaldefs

\usepackage[section]{placeins}
\begin{document}

\begin{frontmatter}
\title{MDCS and PNCC: Multidimensional Curvature Scaling and Principal Nested Constant Curvature Spaces
}
\runtitle{MDCS and PNCC}

\begin{aug}

\author[A]{\fnms{Alfred}~\snm{Kume}\ead[label=e1]{a.kume@kent.ac.uk}}

\author[B]{\fnms{Pauline}~\snm{Weigel}\ead[label=e2]{pauline.weigel@stud.uni-goettingen.de}}

\author[C]{\fnms{Stephan F.}~\snm{Huckemann}\ead[label=e3]{huckeman@math.uni-goettingen.de}}

\address[A]{University of Kent}

\address[B]{University of G\"ottingen}

\address[C]{University of G\"ottingen}

\end{aug}

\begin{abstract}
Distance data are usually represented in a lower-dimensional space by classical multidimensional scaling, which assumes that the distances are consistent with Euclidean geometry, although spherical and hyperbolic representations are often more appropriate. 
We develop a single procedure for fitting a space of constant curvature $\kappa\in\R$ to a matrix of pairwise distances, treating the curvature as a continuous parameter rather than selecting among three separate geometries. The construction rests on the entire function $\C(z)=\cosh\sqrt z$ and a spectral approximation of the associated Gram matrix, the matrix of inner products that points in the curved space would have, with prescribed numbers of positive and negative eigenvalues. The resulting relative-strain profile is continuous and differentiable at $\kappa=0$, where it reduces to classical multidimensional scaling, and its derivative there gives a curvature score computable from one eigendecomposition. 
 

For dimension reduction, we unify the method so that it applies to principal nested spheres, principal component analysis and nested hyperboloid decomposition depending on the curvature; we then extend these methods to affine sections, whose induced curvature changes along the decomposition and which allow a more flexible representation of the data. We complement the literature for the case of negative curvature, and give an exact test of whether the affine offset is needed. Simulations illustrate curvature recovery, and a phylogenetic example shows when a distance-space refinement is required.
\end{abstract}



\end{frontmatter}

%
\clearpage
\section*{Notation}
\addcontentsline{toc}{section}{Notation}
Symbols in order of definition, grouped by part. Symbols local to a single proof are not listed.

\medskip
{\small
\renewcommand{\arraystretch}{1.18}
\begin{longtable}{@{}p{0.25\textwidth}p{0.56\textwidth}p{0.13\textwidth}@{}}
\toprule
Symbol & Meaning & Defined in\\
\midrule
\endfirsthead
\toprule
Symbol & Meaning & Defined in\\
\midrule
\endhead
\bottomrule
\endfoot
\multicolumn{3}{@{}l}{Part I: curvature and dimension}\\
\multicolumn{3}{@{}l}{\emph{Data}}\\
$n$ & number of objects & \S\ref{sec:setup}\\
$d_{ij}$ & distance between objects $i,j$; $d_{ij}=d_{ji}\ge0$, $d_{ii}=0$ & \S\ref{sec:setup}\\
$D$, $D^{(r)}$ & $D=(d_{ij})$; entrywise power $(d_{ij}^r)_{ij}$, so $D^{(2)}$ holds the squared distances & \S\ref{sec:setup}\\
$m$ & dimension of the fitted space & \S\ref{sec:setup}\\
$\kappa\in\R$ & curvature of the fitted space & \S\ref{sec:setup}\\
\multicolumn{3}{@{}l}{\emph{Geometry}}\\
$1_r$, $I_r$, $P_r$ & vector of ones in $\R^r$; unit matrix; $I_r-\frac1r1_r1_r^\top$ & \S\ref{sec:spaces}\\
$\mathrm{Sym}(r)$, $i_\pm(A)$ & symmetric $r\times r$ matrices; numbers of positive, negative eigenvalues & \S\ref{sec:spaces}\\
$\eta$, $\ip{x}{y}_L$ & $\operatorname{diag}(-1,1,\dots,1)$; $x^\top\eta y=\tilde x^\top\tilde y-x^{(0)}y^{(0)}$ & \S\ref{sec:spaces}\\
$\eta_\kappa$, $\ip{x}{y}_\kappa$ & $I_{m+1}$ if $\kappa>0$, $\eta$ if $\kappa<0$; $x^\top\eta_\kappa y$ on $\R^{m+1}$ & \S\ref{sec:spaces}\\
$M^m_\kappa$ & $\{x:\ip{x}{x}_\kappa=1/\kappa\}$ (sheet $x^{(0)}>0$ if $\kappa<0$); $M^m_0=\R^m$ & \S\ref{sec:spaces}\\
$x=(x^{(0)},\tilde x^\top)^\top$ & $\tilde x=(x^{(1)},\dots,x^{(m)})^\top$ & \S\ref{sec:spaces}\\
$e_0$ & $(1,0,\dots,0)\in\R^{m+1}$; $|\kappa|^{-1/2}e_0\in M^m_\kappa$ & \S\ref{sec:spaces}\\
$\C(z)$ & $\cosh\sqrt z$, an entire function & \eqref{eq:Cfun}\\
$\Ck(t)$, $\Sk(t)$ & $\C(-\kappa t^2)$ and $\int_0^t\Ck$ & \eqref{eq:CS}\\
$T_xM^m_\kappa$, $\gamma_{x,\xi}$ & tangent space at $x$; geodesic $\Ck(t)x+\Sk(t)\xi$ & \eqref{eq:geodesic}\\
$d_\kappa(x,y)$ & geodesic distance on $M^m_\kappa$ & \S\ref{sec:spaces}\\
\multicolumn{3}{@{}l}{\emph{Gram matrices and spectra}}\\
$X$ & $n\times(m+1)$ matrix with rows $x_1,\dots,x_n$ & \S\ref{sec:cosmap}\\
Gram matrix & $(\ip{x_i}{x_j}_\kappa)_{ij}=X\eta_\kappa X^\top$ & \S\ref{sec:cosmap}\\
$\Gk(D)$ & $\kappa^{-1}\cos(\sqrt\kappa D)$, $B$, $\kappa^{-1}\cosh(\sqrt{-\kappa}D)$ for $\kappa\gtrless0$ & \eqref{eq:G}\\
$\Phi_\kappa(D)$ & $\Gk(D)-\kappa^{-1}\one\one^\top$, entire in $\kappa$, $\Phi_0=-D^{(2)}/2$ & \eqref{eq:Phi}\\
$\one=1_n$, $P_n$ & as above, with $r=n$ & \S\ref{sec:spaces}\\
$B$ & $-\frac12P_nD^{(2)}P_n$, the classical MDS matrix & \S\ref{sec:cosmap}\\
$\lambda_j$, $u_j$ & eigenpairs of $B$ on $\one^\perp$, $\lambda_1\ge\dots\ge\lambda_{n-1}$ & \S\ref{sec:cosmap}\\
$\lambda_0(\kappa)$ & eigenvalue of $\Gk$ carrying $\kappa^{-1}\one\one^\top$; sign of $\kappa$ & \S\ref{sec:cosmap}\\
$\lambda_j(\kappa)$, $u_j(\kappa)$ & remaining eigenpairs of $\Gk$; $\lambda_j(\kappa)\to\lambda_j$ as $\kappa\to0$ & \S\ref{sec:cosmap}\\
$\mathrm{Sym}(n)$, $i_\pm(Y)$ & symmetric $n\times n$ matrices; numbers of positive and negative eigenvalues (inertia) & Def.~\ref{def:inertia}\\
realisable & there are $x_i\in M^m_\kappa$ with $d_\kappa(x_i,x_j)=d_{ij}$ & Def.~\ref{def:realisable}\\
\multicolumn{3}{@{}l}{\emph{Fit}}\\
$L(\kappa,m)$ & strain: distance from $\Gk(D)$ (or $B$) to the nearest $Y$ representable as $X\eta_\kappa X^\top$ & \eqref{eq:strain}\\
$T(\kappa)$ & total, $L(\kappa,0)$ & Def.~\ref{def:strain}\\
$\rho(\kappa,m)$ & relative strain $L(\kappa,m)/T(\kappa)$ & \eqref{eq:relstrain}\\
$d_{\max}$ & largest distance $\max_{ij}d_{ij}$ & \S\ref{sec:strain}\\
$\hat X(\kappa,m)$ & fitted coordinates & \S\ref{sec:compute}\\
$\dot\rho^{\,2}_m$ & curvature score $d_{\max}^{-2}\,\partial_\kappa\rho^2(0,m)$ & eq.~\eqref{cor:score}\\
$\kappa_-$, $\kappa_+$ & search window $[\kappa_-,\kappa_+)$; $\kappa_-=-20/d_{\max}^2$, $\kappa_+=\pi^2/d_{\max}^2$ & Remark~\ref{sec:degenerate}\\
$\hat\kappa_m$, $\hat m$, $\hat\kappa$ & minimiser of $\rho(\cdot,m)$; selected dimension; $\hat\kappa_{\hat m}$ & Alg.~\ref{alg:kd}\\[4pt]
\multicolumn{3}{@{}l}{Part II: nested decomposition by affine sections}\\
$m$ & current dimension along the decomposition (initially $m=\hat m$) & \S\ref{sec:affine}\\
$\nu$, $\nu^\perp$ & unit normal, $\ip{\nu}{\nu}_\kappa=1$; $\{x:\ip{x}{\nu}_\kappa=0\}$ & \S\ref{sec:affine}\\
$c$, $\Sigma_{\nu,c}$ & offset; affine section $M^m_\kappa\cap\{x:\ip{x}{\nu}_\kappa=c\}$ & \eqref{eq:affsection}\\
$\Sigma_\nu$ & the case $c=0$: totally geodesic section $M^m_\kappa\cap\nu^\perp$ & \S\ref{sec:tg}\\
$\kappa'$ & curvature of $\Sigma_{\nu,c}$, $\kappa/(1-\kappa c^2)$ & \eqref{eq:kappaprime}\\
$\Skinv$, $t$ & inverse of $\Sk$; signed geodesic distance $\Skinv(\ip{x}{\nu}_\kappa)$ to $\Sigma_{\nu}$ & Prop.~\ref{prop:affproj}\\
$\pi_\nu$, $\pi_{\nu,c}$ & nearest-point projections onto $\Sigma_\nu$ and $\Sigma_{\nu,c}$ & \eqref{eq:proj}, \eqref{eq:affproj1}\\
$\bar x$, $S$ & mean of the rows of $X$; centred scatter $\sum_i(x_i-\bar x)(x_i-\bar x)^\top$ & Prop.~\ref{prop:affine}\\
$F_{\mathrm{aff}}$, $F_{\mathrm{ex}}$ & relaxed and exact affine criteria & Prop.~\ref{prop:affine}, \eqref{eq:Fex}\\
$F(\nu)$ & relaxed criterion at $c=0$, $\sum_i\ip{x_i}{\nu}_\kappa^2$ & Prop.~\ref{prop:kpca}\\
$\theta_j$, $\hat\theta$ & eigenvalues of $S\eta_\kappa$ (or $X^\top X\eta_\kappa$ at $c=0$); the fitted, smallest positive one & Prop.~\ref{prop:affine}\\
$\nu=(\nu^{(0)},\tilde\nu)$ & first coordinate of $\nu$ and the remaining $m$ & \S\ref{sec:tg}\\
$c^\ast(\nu)$ & optimal offset for a given $\nu$ & \eqref{eq:offset}\\
$\mathcal F$ & offset test statistic & \eqref{eq:offsettest}\\
$r$; $\kappa_k$, $r_k$ & discarded share at a stage; curvature and share after stage $k$ & \eqref{eq:stagepct}\\
$\phi_\kappa$ & display chart (Poincar\'e disc or stereographic) & \eqref{eq:stereo}\\
\end{longtable}}
\addtocounter{table}{-1}
\clearpage

\section{Introduction}
\label{sec:intro}

 Many data sets arrive not as coordinates but as a matrix of pairwise distances: evolutionary distances between taxa, distances between shapes, or path lengths in a network. The classical way to visualise these high dimensional objects 
%
%
 is multidimensional scaling (MDS) \citep{schoenberg1935,youngHouseholder1938,torgerson1958,gower1966}, which places the objects in a Euclidean space whose inter-point distances approximate the observed ones. An additional step is then to visualise the data in lower dimensional subspaces which optimally explain the high dimensional data in some dimension that can be easy to visualise.
  Euclidean space is, however, only one of three model geometries of constant curvature. Tree-like data are often represented more faithfully in hyperbolic space, of negative curvature, and directional or bounded data on the sphere, of positive curvature; for each of these, embedding theory is well developed \citep{wilson2014,tabaghi2020hdm,kellerressel2020hydra}. The curvature itself is sometimes chosen from the data at a fixed sign which in fact imposes the geometry on these model spaces: scaled torus PCA \citep{zoubouloglou2023stpca} maps multivariate angles to a sphere whose radius is estimated jointly, before principal nested spheres are applied; hydra+ \citep{kellerressel2020hydra} estimates a hyperbolic space jointly with curvature. Many of these approaches use a particular measure of fit based on direct entry wise comparison of the distance matrices. A procedure that can be numerically demanding and also the method can very sensitive to distance outliers. 

In existing approaches the three geometries are treated as separate models, and the analyst must decide in advance which one to fit. This has two drawbacks. First, it is hard to tell whether a data set is genuinely curved or merely close to flat, since the spherical and hyperbolic constructions do not always align continuously into the Euclidean one. Second, the choice of geometry is disconnected from the subsequent dimension reduction: principal nested spheres \citep{jung2012pns} and PCA are separate procedures. For hyperbolic space, nested decompositions by geodesic submanifolds have been developed \citep{fan2022nested,tabaghi2024sfpca}, as have horospherical projections \citep{chami2021horopca}, and, beyond space forms, nested decompositions by smooth submanifolds \citep{su2025nested}, but each works at a fixed curvature: none treats these as continuos measures through  zero curvature into principal nested spheres and PCA directly from the data. 
This paper in a attempt to address that gap for the spaces of constant curvature.


In this paper we treat the curvature $\kappa\in\R$ as a continuous parameter. A single analytic transform of the distances $d_{ij}$, applied entrywise, $d_{ij}\mapsto\kappa^{-1}\cosh\big(d_{ij}\sqrt{-\kappa}\big)$ (read as $\kappa^{-1}\cos(d_{ij}\sqrt{\kappa})$ for $\kappa>0$), supplies the Gram matrix for all three geometries and reduces to classical MDS at $\kappa=0$. This gives a unified curvature measure which allows a nice transition to $\kappa=0$, and the wiyth nested principle subspace decomposition principle immediately available for the three geometries. The closest existing method, Hydra \citep{kellerressel2020hydra}, uses the same spectral construction, with prescribed numbers of positive and negative eigenvalues, at a fixed negative curvature; our framework extends it to all signs of curvature, makes the relative strain comparable through $\kappa=0$, and couples it with a nested decomposition of submanifolds of the fitted space. For choosing $\kappa$, the closest work is \citet{lubold2023}: they apply the same transform to a distance matrix estimated from a network and pick the curvature at which one eigenvalue vanishes, separately on each side of zero and with $|\kappa|$ bounded away from it.

Our contributions are as follows. We restate in one analytic form, valid for all $\kappa$ and regular at $\kappa=0$, the classical conditions for a distance matrix to be realisable in a space of constant curvature, that is, generated exactly by points of that space (Theorem~\ref{thm:exact}; cf.\ \citealp{schoenberg1935,begelfor2005} and \citealp[Lemma~2.1]{lubold2023}). We introduce a relative-strain profile, a function of curvature and dimension that is evaluated in closed form, is continuous through $\kappa=0$ and has an explicit derivative there; this derivative is a curvature score computable from one eigendecomposition (Theorem~\ref{thm:cont} and \eqref{cor:score}). In particular, the sign of the curvature score indicates on which side of $\kappa=0$ the strain decreases: a positive score means that some small negative curvature fits better than the flat model, and a negative score that some small positive curvature does. It is an indicator of the sign of curvature, not a calibrated test.
We also show that the profile degenerates in the limit as $\kappa\to-\infty$ (Proposition~\ref{prop:degenerate}), so that the curvature estimate must be sought at an interior minimiser on a scale-free window. 

For dimension reduction, we fit affine sections $\ip{x}{\nu}_\kappa=c$ by one eigenproblem and one projection formula valid for all $\kappa$; the induced curvature changes along the nested sections of codimension one, and an exact test decides whether the offset is needed (Section~\ref{sec:affine}), extending the spherical procedure of \citet{eltzner2018torus}. The totally geodesic sections, $c=0$, are the special case that keeps the curvature fixed: it covers principal nested great spheres ($\kappa>0$), PCA ($\kappa=0$) and the hyperbolic decomposition ($\kappa<0$), with PCA recovered as the flat limit (after Proposition~\ref{prop:affine}). Algorithm~\ref{alg:pipeline} assembles these steps into one procedure, from a distance matrix to a two-dimensional display.

The paper is organised in two parts. Part~I (Sections~\ref{sec:setup}--\ref{sec:profile}) chooses the curvature and dimension: Section~\ref{sec:setup} sets out the geometry and the $\kappa$-cosine map, Section~\ref{sec:exact} characterises when a distance matrix is realisable, and Section~\ref{sec:profile} develops the strain profile, its behaviour at $\kappa=0$ and its degeneracy. Part~II (Section~\ref{sec:affine}) treats nested decomposition by affine sections, with the totally geodesic sections as the case $c=0$, ending with the complete pipeline. Section~\ref{sec:numerics} illustrates the method on simulated data and on gene-tree variation across the 20 chromosomes of baboons, and Section~\ref{sec:novelty} discusses related work.

\part{Curvature and dimension}

\section{Geometric framework and the $\kappa$-cosine map}
\label{sec:setup}

Throughout, the data are $n$ objects with pairwise distances $d_{ij}=d_{ji}\ge0$, $d_{ii}=0$, collected in the matrix $D=(d_{ij})$, with entrywise powers $D^{(r)}=(d_{ij}^r)$; $m\ge1$ is the dimension of the space in which they are to be represented, and $\kappa\in\R$ its curvature. To treat the three geometries in one framework we place each in the same ambient space $\R^{m+1}$, equipped with a bilinear form that depends on $\kappa$. The sphere and the hyperboloid are then level sets of one quadratic form, and Euclidean space appears as their common limit as $\kappa\to0$. 

\subsection{Spaces of constant curvature}
\label{sec:spaces}

Write $1_r=(1,\dots,1)^\top\in\R^r$, $I_r$ for the $r\times r$ unit matrix, 
$\mathrm{Sym}(r)$ for the real symmetric $r\times r$ matrices, $i_+(A)$ and $i_-(A)$ for the numbers of positive and negative eigenvalues of $A\in\mathrm{Sym}(r)$, and
\[
 \eta=\operatorname{diag}(-1,1,\dots,1),\qquad \ip{x}{y}_L=x^\top\eta y=\tilde x^\top\tilde y-x^{(0)}y^{(0)},\qquad x=(x^{(0)},\tilde x^\top)^\top,\ \tilde x=(x^{(1)},\dots,x^{(m)})^\top .
\]
The spaces of constant curvature $\kappa$ and dimension $m$ are
\begin{align*}
 \kappa>0:&\quad M^m_\kappa=\tfrac1{\sqrt\kappa}\,\mathbb S^m=\big\{x\in\R^{m+1}:\lVert x\rVert=\tfrac1{\sqrt\kappa}\big\}, && d_\kappa(x,y)=\tfrac1{\sqrt\kappa}\arccos(\kappa\,x^\top y);\\
 \kappa=0:&\quad M^m_0=\R^m, && d_0(x,y)=\lVert x-y\rVert;\\
 \kappa<0:&\quad M^m_\kappa=\tfrac1{\sqrt{-\kappa}}\,\mathbb H^m=\big\{x\in\R^{m+1}:\ip{x}{x}_L=\tfrac1\kappa,\ x^{(0)}>0\big\}, && d_\kappa(x,y)=\tfrac1{\sqrt{-\kappa}}\operatorname{arcosh}(\kappa\ip{x}{y}_L).
\end{align*}
To treat both curved cases at once we write $\eta_\kappa=I_{m+1}$ for $\kappa>0$ and $\eta_\kappa=\eta$ for $\kappa<0$, and $\ip{x}{y}_\kappa=x^\top\eta_\kappa y$; then $M^m_\kappa=\{x:\ip{x}{x}_\kappa=1/\kappa\}$ (with $x^{(0)}>0$ if $\kappa<0$) in both cases.
For $\kappa>0$ this is the sphere of radius $\kappa^{-1/2}$. For $\kappa<0$ it is the hyperboloid model of hyperbolic space of radius $|\kappa|^{-1/2}$, with $\ip{\cdot}{\cdot}_L$ the Lorentzian form of signature $(m,1)$. In both cases the point $|\kappa|^{-1/2}e_0$, with $e_0=(1,0,\dots,0)^\top\in\R^{m+1}$, lies on $M^m_\kappa$; its tangent plane there is $x^{(0)}=|\kappa|^{-1/2}$, and as $\kappa\to0$ the surface $M^m_\kappa$ flattens onto this plane, identified with $M^m_0=\R^m$.
For convenience we use the entire function
\begin{equation}
 \C(z)=\cosh\sqrt z=\sum_{k\ge0}\frac{z^k}{(2k)!},
 \label{eq:Cfun}
\end{equation}
that is analytic in $z$ and defines two real functions:
\begin{equation}
 \Ck(t)=\C(-\kappa t^2)=
 \begin{cases}
  \cos(\sqrt\kappa\,t), & \kappa>0,\\
  1, & \kappa=0,\\
  \cosh(\sqrt{-\kappa}\,t), & \kappa<0,
 \end{cases}
 \qquad
 \Sk(t)=\int_0^t\Ck(u)\,du=
 \begin{cases}
  \dfrac{\sin(\sqrt\kappa\,t)}{\sqrt\kappa}, & \kappa>0,\\[1ex]
  t, & \kappa=0,\\[0.5ex]
  \dfrac{\sinh(\sqrt{-\kappa}\,t)}{\sqrt{-\kappa}}, & \kappa<0.
 \end{cases}
 \label{eq:CS}
\end{equation}
Both are real-analytic in $(\kappa,t)$, $\Ck'=-\kappa \Sk$, $\Sk'=\Ck$, and
\begin{equation}
 \Ck(t)^2+\kappa\,\Sk(t)^2=1 .
  \label{eq:pythag}
\end{equation}
For $x\in M^m_\kappa$ the tangent space is $T_xM^m_\kappa=\{\xi\in\R^{m+1}:\ip{x}{\xi}_\kappa=0\}$, on which $\ip{\cdot}{\cdot}_\kappa$ is positive definite, and it can be shown that the unit-speed geodesic with $\gamma_{x,\xi}(0)=x$ and $\dot\gamma_{x,\xi}(0)=\xi$, $\ip{\xi}{\xi}_\kappa=1$, is
\begin{equation}
 \gamma_{x,\xi}(t)=\Ck(t)\,x+\Sk(t)\,\xi,\qquad t\in\R :
 \label{eq:geodesic}
\end{equation}
by \eqref{eq:pythag} it stays on $M^m_\kappa$ with unit speed, and its acceleration $-\kappa\,\gamma_{x,\xi}$ is normal to $M^m_\kappa$.
With this metric $M^m_\kappa$ has constant sectional curvature $\kappa$.


\subsection{The $\kappa$-cosine map}
\label{sec:cosmap}

The link between distances and this geometry is a law of cosines. On the sphere and the hyperboloid, the ambient inner product of two points is an analytic function of their geodesic distance $d_\kappa(x,y)$, and the same function covers both signs of $\kappa$.

\begin{lemma}[$\kappa$-law of cosines]
\label{lem:cosines}
For $\kappa\neq0$ and $x,y\in M^m_\kappa$,
\begin{equation}
 \kappa\,\ip{x}{y}_\kappa=\Ck\big(d_\kappa(x,y)\big)=\C\big(-\kappa\,d_\kappa(x,y)^2\big).
\end{equation}
\end{lemma}
The proof is given in Appendix~\ref{app:proofs}.

Applied entrywise to $D$, Lemma~\ref{lem:cosines} turns the data into a candidate Gram matrix, where the \emph{Gram matrix} of points $x_1,\dots,x_n\in M^m_\kappa$ is the matrix $\Gk(D)=(\ip{x_i}{x_j}_\kappa)_{ij}=X\eta_\kappa X^\top$ of their inner products, where $X\in\R^{n\times(m+1)}$ having rows $x_i$. 
We define  entrywise 
\begin{equation}
 \Gk(D)=\begin{cases}
 \kappa^{-1}\cos(\sqrt\kappa\,D), & \kappa>0,\\[2pt]
 B, & \kappa=0,\\[2pt]
 \kappa^{-1}\cosh(\sqrt{-\kappa}\,D), & \kappa<0,
 \end{cases}
 \label{eq:G}
\end{equation}
with 
$$P_n=I_n-\frac1n\one\one^\top \quad G_0(D)=B=-\tfrac12P_nD^{(2)}P_n.$$ 
Note that $B$ is the matrix of classical MDS, and $\Gk$ is not continuous at $\kappa=0$.
However for  $\kappa\neq0$
\begin{equation}
 \Gk(D)=\kappa^{-1}\C(-\kappa D^{(2)})=\kappa^{-1}\one\one^\top+\Phi_\kappa(D),
 \label{eq:Gunified}
\end{equation}

where
\begin{equation}
 \Phi_\kappa(D)=\frac{\C(-\kappa D^{(2)})-\one\one^\top}{\kappa}=-\frac{D^{(2)}}{2}+\frac{\kappa}{24}D^{(4)}-\frac{\kappa^2}{720}D^{(6)}+\cdots
 \label{eq:Phi}
\end{equation}
is entire in $\kappa$ (entrywise), with $\Phi_0=-D^{(2)}/2$; here and throughout, powers of $D$ are Hadamard (entrywise) powers, $D^{(2k)}=(d_{ij}^{2k})_{ij}$. 

At $\kappa=0$ the rank-one term $\kappa^{-1}\one\one^\top$ is removed by double centring: $B=G_0(D)=P_n\Phi_0P_n$. We write the spectral decomposition of $B$ on $\one^\perp$ as $B=\sum_{j=1}^{n-1}\lambda_ju_ju_j^\top$ with $\lambda_1\ge\cdots\ge\lambda_{n-1}$ and $(u_1,\ldots,u_{n-1})$ an orthonormal basis of $\one^\perp$.

For $\kappa\neq0$ we use the same letters for the spectrum of $\Gk$, separating the one eigenvalue that carries the rank-one term. Let $\lambda_0(\kappa)$ be $\kappa^{-1}$ times the largest eigenvalue of $\C(-\kappa D^{(2)})$, and let $\lambda_1(\kappa)\ge\cdots\ge\lambda_{n-1}(\kappa)$ be the remaining eigenvalues of $\Gk$. The corresponding orthonormal eigenvectors are $u_j(\kappa)$, $j=0,\dots,n-1$. Since $\C(-\kappa D^{(2)})$ has unit diagonal, its largest eigenvalue is at least $1$, so $\lambda_0(\kappa)$ has the sign of $\kappa$; for $\kappa<0$ the entries of $\C(-\kappa D^{(2)})$ are positive and, by the Perron--Frobenius theorem \citep[Thm.~8.2.2]{hornjohnson2013}, $\lambda_0(\kappa)$ is the eigenvalue of $\Gk$ of largest modulus. For small $|\kappa|$, $\lambda_0(\kappa)=n/\kappa+O(1)$ while $\lambda_j(\kappa)\to\lambda_j$ and $u_j(\kappa)\to u_j$ for $j\ge1$ (Theorem~\ref{thm:cont}); this is why no separate notation is needed on the two sides of $\kappa=0$.

The realisability conditions below, and the strain of Section~\ref{sec:profile}, are stated through the signs of eigenvalues.

\begin{definition}[Inertia]
\label{def:inertia}
Let $\mathrm{Sym}(n)$ be the space of real symmetric $n\times n$ matrices. For $Y\in\mathrm{Sym}(n)$, $i_+(Y)$ and $i_-(Y)$ denote the numbers of positive and negative eigenvalues of $Y$, counted with multiplicity, and the pair $(i_+(Y),i_-(Y))$ is the \emph{inertia} of $Y$.
\end{definition}

\section{Unified expressions across curvatures}
\label{sec:exact}

\begin{definition}[Realisability]
\label{def:realisable}
The matrix $D$ is \emph{realisable} in $M^m_\kappa$ if there are points $x_1,\ldots,x_n\in M^m_\kappa$ with $d_\kappa(x_i,x_j)=d_{ij}$ for all $i,j$; such points are a \emph{configuration} realising $D$.
\end{definition}
see e.g. \citet[Lemma~2.1]{lubold2023}. We restate them in the form used in the rest of the paper and also the proof in appendix.

\begin{theorem}[Unified framework]
\label{thm:exact}
\keepbold{The matrix $D$ is realisable in $M^m_\kappa$ if and only if
\[
 \begin{cases}
  d_{ij}\le\dfrac{\pi}{\sqrt\kappa},\ \ \Gk(D)\succeq0,\ \ \operatorname{rank}\Gk(D)\le m+1 & \text{for }\kappa>0,\\[6pt]
  G_0(D)\succeq0,\ \ \operatorname{rank}G_0(D)\le m & \text{for }\kappa=0,\\[4pt]
  i_+\big(\Gk(D)\big)\le m,\ \ i_-\big(\Gk(D)\big)=1 & \text{for }\kappa<0,
 \end{cases}
\]
with $G_0(D)=B$; we refer to the three cases as (a), (b), (c).}
In each case the configuration is unique up to isometry of $M^m_\kappa$, and for $\kappa\neq0$ it is given by the rows of any $X\in\R^{n\times(m+1)}$ with $\Gk(D)=X\eta_\kappa X^\top$.
\end{theorem}

The proof is given in Appendix~\ref{app:proofs}.

In words, for $\kappa\neq0$ the matrix $D$ is realisable in $M^m_\kappa$ exactly when $\Gk(D)$ factorises as $X\eta_\kappa X^\top$ with $X\in\R^{n\times(m+1)}$, 
and the Euclidean case is the limit of this statement as $\kappa\to0$ (Theorem~\ref{thm:cont}). Real distance data are rarely realisable exactly. The next section therefore measures how far $\Gk(D)$ is from the nearest matrix with the inertia required by Theorem~\ref{thm:exact}. This gives a strain profile in $\kappa$ that is continuous at $\kappa=0$ and can be used to assess curvature from noisy data.

\section{A curvature-continuous strain profile}
\label{sec:profile}

Real distance data are rarely exactly aligned with the space $M^m_\kappa$, so we seek an appropriate measure of departure (residuals) which is to be used to optimally fit the data to some valid $M^m_\kappa$. Two kinds of residuals are used in the literature, measured in different spaces: strain, in Gram space, and stress, in distance space. They are not comparable, and much of the difference between methods comes down to which is used. We base curvature selection on strain, because it is computed in closed form for every $\kappa$ and, as we show, is smooth through $\kappa=0$.

\subsection{Strain and relative strain}
\label{sec:strain}

\begin{definition}[Strain and relative strain]
\label{def:strain}
\emph{Strain} is measured in \emph{Gram} space. The \emph{strain profile} is the distance to the nearest matrix in $\mathrm{Sym}(n)$ with the inertia allowed by Theorem~\ref{thm:exact} (Section~\ref{sec:cosmap}), that is, to the nearest matrix representable as $X\eta_\kappa X^\top$ with $X\in\R^{n\times(m+1)}$ (as $XX^\top$ with $X\in\R^{n\times m}$ at $\kappa=0$):
\begin{equation}
 L(\kappa,m)=
 \begin{cases}
  \min\big\{\|\Gk(D)-Y\|_F:\ Y\in\mathrm{Sym}(n),\ i_+(Y)\le m+1,\ i_-(Y)=0\big\}, & \kappa>0,\\[2pt]
  \min\big\{\|B-Y\|_F:\ Y\in\mathrm{Sym}(n),\ i_+(Y)\le m,\ i_-(Y)=0\big\}, & \kappa=0,\\[2pt]
  \min\big\{\|\Gk(D)-Y\|_F:\ Y\in\mathrm{Sym}(n),\ i_+(Y)\le m,\ i_-(Y)\le 1\big\}, & \kappa<0.
 \end{cases}
 \label{eq:strain}
\end{equation}
The \emph{total} is $T(\kappa)=L(\kappa,0)$. We define the \emph{relative strain} as
\begin{equation}
 \rho(\kappa,m)=L(\kappa,m)/T(\kappa),\qquad T(\kappa)>0,
 \label{eq:relstrain}
\end{equation}
the fraction of the residual component discarded rather than the amount explained by the geometry. It is a scale-free measure of fit and, as shown below, smooth in $\kappa$ through $\kappa=0$, which makes it our criterion for curvature selection.
\end{definition}

\keepbold{\begin{corollary}\label{cor:realisable}
For $\kappa\le0$, $D$ is realisable in $M^m_\kappa$ if and only if $L(\kappa,m)=0$. For $\kappa>0$ the same holds when $\max_{ij}d_{ij}\le\pi/\sqrt\kappa$.
\end{corollary}
\begin{proof}
$L(\kappa,m)=0$ exactly when $\Gk(D)$ (or $G_0(D)=B$) lies in the set over which \eqref{eq:strain} minimises, i.e.\ satisfies the inertia conditions of Theorem~\ref{thm:exact}; together with the distance bound for $\kappa>0$ this is realisability by Theorem~\ref{thm:exact}.
\end{proof}}

\emph{Strain} defined as above compares Gram matrices: for a configuration $X$ on $M^m_\kappa$ it is $\lVert\Gk(D)-X\eta_\kappa X^\top\rVert_F^2$, which at $\kappa=0$ is the criterion of classical MDS \citep{torgerson1958,gower1966}; its minimum over $X$ is $L(\kappa,m)^2$, available in closed form by one eigendecomposition, as shown below in \eqref{eq:closedL}.

By the Hoffman--Wielandt inequality \citep[Theorem 6.3.5]{hornjohnson2013}, the minimum in \eqref{eq:strain} is attained by keeping the eigenvalues of $\Gk(D)$ whose signs the inertia of $Y$ allows and setting the others to zero. The key observation is that $\lambda_0(\kappa)$ always has the sign of $\kappa$: it is the largest eigenvalue of $\Gk$ for $\kappa>0$ (it is positive, as $\tr\Gk=n/\kappa$) and the most negative one for $\kappa<0$.  
Among $\lambda_1(\kappa),\dots,\lambda_m(\kappa)$ only the non-negative ones are kept. Hence, for every $\kappa$ and $m$,
\begin{equation}
 L(\kappa,m)^2=\sum_{j\ge1}\lambda_j(\kappa)^2-\sum_{j=1}^{m}\max\big(\lambda_j(\kappa),0\big)^2,\qquad T(\kappa)^2=\sum_{j\ge1}\lambda_j(\kappa)^2 ,
 \label{eq:closedL}
\end{equation}
 and 
\begin{equation}
 \rho(\kappa,m)^2=1-\frac{\sum_{j=1}^{m}\max\big(\lambda_j(\kappa),0\big)^2}{T(\kappa)^2},
 \label{eq:pythagL}
\end{equation}
so $\rho^2$ is the proportion of the total not captured by the retained eigenvalues, as one minus the proportion of variance explained in principal component analysis.

In Theorem~\ref{thm:cont} we assume $\lambda_m>\max(\lambda_{m+1},0)$; then $\lambda_m(\kappa)>0$ near $\kappa=0$, so for fixed $m$ the function $\rho(\cdot,m)$ is smooth in a neighbourhood of $\kappa=0$.

\begin{remark}[A note in the diagonal constraint]
\label{rem:rhoeps}
Note that in any embeding choice the diagonal entries of $\Gk(D)$ are all equall and fixed at $1/\kappa$ for $\kappa\neq0$.
This is not the case in the minimisation of \eqref{eq:strain}, which is unconstrained in the diagonal but  numerically
efficient. 
\end{remark}


\begin{remark} 
Since $\Gk(cD)=c^2\,G_{c^2\kappa}(D)$ for $c>0$,  $\rho$ is unchanged when $D$ is replaced by $cD$ and $\kappa$ by $\kappa/c^2$.
A curvature is therefore large or small only relative to the scale of the data. With $d_{\max}=\max_{ij}d_{ij}$, the quantity $\sqrt{|\kappa|}\,d_{\max}$ is the largest distance in units of the radius $|\kappa|^{-1/2}$. For $\kappa>0$, that distance is $\pi$, hence $\kappa\le\pi^2/d_{\max}^2$ in Theorem~\ref{thm:exact}(a). 
\end{remark}
\emph{Comparison with first zero eigenvalue} of \citet{lubold2023} and \citet{wilson2014}. They estimate $\kappa$ and $m$ from the $G_{\kappa}$ by choosing the value at which they notice  near to zero eigenvalue, while searching for $\kappa$ on some $[a,b]$ and $[-b,-a]$ separately for some $0<a<b$ \citep[eq.~(7)]{lubold2023}. The relative strain that we use differs from theirs in :
  
(i) $\rho(\kappa,m)$ uses the whole spectrum set of eigenvalues.

(ii) Curvature and dimension are chosen together from the profiles $\rho(\cdot,m)$, whereas a vanishing eigenvalue can hold for any $m$. 

(iii) As defined, under a fixed dimension $m$, $\rho$ is a function of $\kappa\in[\kappa_-,\kappa_+)$, and smooth at $\kappa=0$ with the closed-form derivative \eqref{cor:score}.


One of the alternatives to strain is \emph{Stress}. It compares distances directly, with some additional weights for the differences. The raw stress is $\sum_{i<j}w_{ij}(\hat d_{ij}-d_{ij})^2$ or the squared-distance stress (\textsc{sstress}) is $\sum_{i<j}w_{ij}(\hat d_{ij}^{\,2}-d_{ij}^2)^2$. Analogue to $\rho(\kappa,m)$ the relative distance error is also used:  $\varepsilon$, $\varepsilon^2=\sum_{i<j}(\hat d_{ij}-d_{ij})^2/\sum_{i<j}d_{ij}^2$ defined as above. As defined these alternative measures can not be minimised in closed form and are minimised iteratively, as in metric MDS, in hydra+ and in scaled torus PCA
The strain minimisation however simplifies to a single eigendecomposition per entry $\kappa$.

\subsection{Computing the fitted coordinates in the embedding space $M^m_\kappa$}
\label{sec:compute}

Provided that $\kappa\in\R$ and $m\in\{0,\dots,n-1\}$ are known, we propose the following procedure to compute the strain profile and the fitted coordinates in $M^m_\kappa$ for any $\kappa\in\R$ and $m\in\{0,\dots,n-1\}$.
\paragraph{Procedure} To compute $L(\kappa,m)$ and the fitted coordinates $\hat X(\kappa,m)$:
\begin{enumerate}[label=\arabic*.,itemsep=2pt]
\item Form $\Gk(D)=\kappa^{-1}\C(-\kappa D^{(2)})$ 
\item Derive the corresponding eigenpairs $\lambda_j(\kappa),u_j(\kappa)$, $j=0,\dots,n-1$ (as in Section~\ref{sec:cosmap}). 
\item Evaluate $L(\kappa,m)$ by \eqref{eq:closedL} and $\rho(\kappa,m)=L(\kappa,m)/T(\kappa)$.
\item Form the $n\times(m+1)$ matrix with columns $|\lambda_0(\kappa)|^{1/2}u_0(\kappa)$ and $\max\big(\lambda_j(\kappa),0\big)^{1/2}u_j(\kappa)$, $j=1,\dots,m$, the sign of $u_0(\kappa)$ chosen so that its entries are positive (omit the first column at $\kappa=0$).\footnote{For $\kappa<0$, $-\Gk(D)=|\kappa|^{-1}\cosh(\sqrt{-\kappa}\,D)$ has all entries $\ge|\kappa|^{-1}>0$, since $\cosh\ge1$, so by Perron's theorem \citep[Thm.~8.2.2]{hornjohnson2013} its largest eigenvalue $|\lambda_0(\kappa)|$ is simple and $u_0(\kappa)$ can be taken entrywise positive; hence $x_i^{(0)}>0$ for all $i$. 
} Rescale each row $x$ onto $M^m_\kappa$, $x\mapsto x/(\kappa\ip{x}{x}_\kappa)^{1/2}$ (no rescaling at $\kappa=0$). The rows are $\hat X(\kappa,m)$.
\end{enumerate}
Before the rescaling of Step~4, the matrix $X$ of Step~4 satisfies $X\eta_\kappa X^\top=Y$, the minimiser in \eqref{eq:strain}. In the following we show that the procedure is continuous in $\kappa$ and differentiable at $\kappa=0$, and that the fitted coordinates converge to classical MDS coordinates as $\kappa\to0$.

\subsection{Behaviour at $\kappa=0$}
\label{sec:atzero}

\begin{theorem}[Continuity and first-order expansion at $\kappa=0$]
\label{thm:cont}
Assume $\lambda_m>\max(\lambda_{m+1},0)$, let $B_{>m}=\sum_{j>m}\lambda_ju_ju_j^\top$ be the discarded part of $B$, and
\begin{equation}
 E=P_n\Big(\frac{D^{(4)}}{24}-\frac{(D^{(2)}\one)(D^{(2)}\one)^\top}{4n^2}\Big)P_n .
 \label{eq:E}
\end{equation}
As $\kappa\to0$:
\begin{enumerate}[label=(\roman*),itemsep=1pt]
\item $\lambda_0(\kappa)=n/\kappa+O(1)$, while $\lambda_j(\kappa)\to\lambda_j$ for $j=1,\ldots,n-1$, and $u_j(\kappa)\to u_j$ up to sign when $\lambda_j$ is are uniquely defined;
\item
\begin{align}
 L(\kappa,m)^2&=L(0,m)^2+2\kappa\,\tr(B_{>m}E)+O(\kappa^2),\label{eq:L2exp}\\
 T(\kappa)^2&=T(0)^2+2\kappa\,\tr(BE)+O(\kappa^2),\label{eq:T2exp}
\end{align}
and $\rho^2=L^2/T^2$ is differentiable at $\kappa=0$ with derivative
\begin{equation}
 \partial_\kappa\rho^2(0,m)=\frac{2}{T(0)^2}\Big(\tr(B_{>m}E)-\rho(0,m)^2\,\tr(BE)\Big).
 \label{eq:score}
\end{equation}
\end{enumerate}
\end{theorem}
The proof is given in Appendix~\ref{app:proofs}.

\subsection*{General remarks}\label{sec:remarks}

\begin{remark}[Curvature score]\label{rem:score}
By \eqref{eq:score}, the curvature score
\begin{equation}
 \dot\rho^{\,2}_m=d_{\max}^{-2}\,\partial_\kappa\rho^2(0,m)
 \label{cor:score}
\end{equation}
(divided by $d_{\max}^2$ so that it does not depend on the units of $D$) is computable from a single eigendecomposition of $B$. If $\dot\rho^{\,2}_m<0$, some small positive curvature fits better than the flat model in dimension $m$; if $\dot\rho^{\,2}_m>0$, some small negative curvature does.

This could be a good indicator for the sign of the curvature, and can be used in the initial process of choosing the geometrical model.
Similarly  $\partial_\kappa L^2(0,m)=2\tr(B_{>m}E)$.
\end{remark}

\begin{remark}[Regularity for any $\kappa\ne 0$]\label{rem:regularity}
Note that $T$ is still continuous wherever $T>0$ so the condition on the distinct $\lambda_m$ to the remaining eigenvalues is so that $L$ is also continuous  resulting in $\rho=L/T$ being the same. 
\end{remark}



\begin{remark}[The limit $\kappa\to0$: classical MDS]
\label{rem:mds-limit}
Near $\kappa=0$ the geometry of last $m$ coordinates of $M^m_\kappa$ is Euclidean.
On $M^m_\kappa$ for $\kappa \ne 0$ the geodesic distance can be determined by the last $m$ coordinates. Write $\tilde x_i=(x_i^{(1)},\dots,x_i^{(m)})^\top$ for the last $m$ coordinates of $x_i$, as in Section~\ref{sec:spaces}, and $\hat d_{ij}=d_\kappa(x_i,x_j)$. By Lemma~\ref{lem:cosines},
\[
 \C(-\kappa\hat d_{ij}^2)=\kappa\ip{x_i}{x_j}_\kappa=|\kappa|\,x_i^{(0)}x_j^{(0)}+\kappa\,\tilde x_i^\top \tilde x_j .
\]
Since $\sgn(\kappa)(x_i^{(0)})^2+|\tilde x_i|^2=1/\kappa$ then $|\kappa|(x_i^{(0)})^2=1-\kappa|\tilde x_i|^2$, so, with $x_i^{(0)}>0$, the first coordinate is being determined by $\tilde x_i$ and
\[
 \C(-\kappa\hat d_{ij}^2)=\sqrt{(1-\kappa|\tilde x_i|^2)(1-\kappa|\tilde x_j|^2)}+\kappa\,\tilde x_i^\top \tilde x_j .
\]
For bounded $\tilde x_i$, expanding $\C(z)=1+z/2+O(z^2)$ on the left and the square root on the right,
\[
 1-\tfrac{\kappa}{2}\hat d_{ij}^2+O(\kappa^2)=1-\tfrac{\kappa}{2}\big(|\tilde x_i|^2+|\tilde x_j|^2\big)+\kappa\,\tilde x_i^\top \tilde x_j+O(\kappa^2)
 =1-\tfrac{\kappa}{2}|\tilde x_i-\tilde x_j|^2+O(\kappa^2),
\]
so $\hat d_{ij}^2=|\tilde x_i-\tilde x_j|^2+O(\kappa)$.
The fitted distances therefore approach those of classical MDS.
For the fitted coordinates it suffices to check that the unnormalised rows of Step~4 already have the required norm to first order. The $i$th row $x_i$ of $\big[\,|\lambda_0|^{1/2}u_0,\ \lambda_1^{1/2}u_1,\ \ldots,\ \lambda_m^{1/2}u_m\,\big]$ has
\[
 \kappa\ip{x_i}{x_i}_\kappa=\kappa\lambda_0\,u_{0i}^2+\kappa\sum_{j=1}^m\lambda_j\,u_{ji}^2=1+O(\kappa),
\]
since $\kappa\lambda_0(\kappa)=n+O(\kappa)$ and $u_0(\kappa)\to\one/\sqrt n$, while $\lambda_j(\kappa)\to\lambda_j$, $u_j(\kappa)\to u_j$ for $1\le j\le m$ (Theorem~\ref{thm:cont}). So the normalisation of Step~4 changes each row by a factor $1+O(\kappa)$, and the last $m$ columns of $\hat X(\kappa,m)$ converge to the classical MDS coordinates $[\lambda_1^{1/2}u_1,\ldots,\lambda_m^{1/2}u_m]$, up to sign or an orthogonal transformation.
\end{remark}

%
By Remark~\ref{rem:mds-limit}, the Procedure is a curved analogue of classical MDS, its $\kappa=0$ case. 

\begin{figure}[!htbp]
\centering
\safeincludegraphics[width=\textwidth]{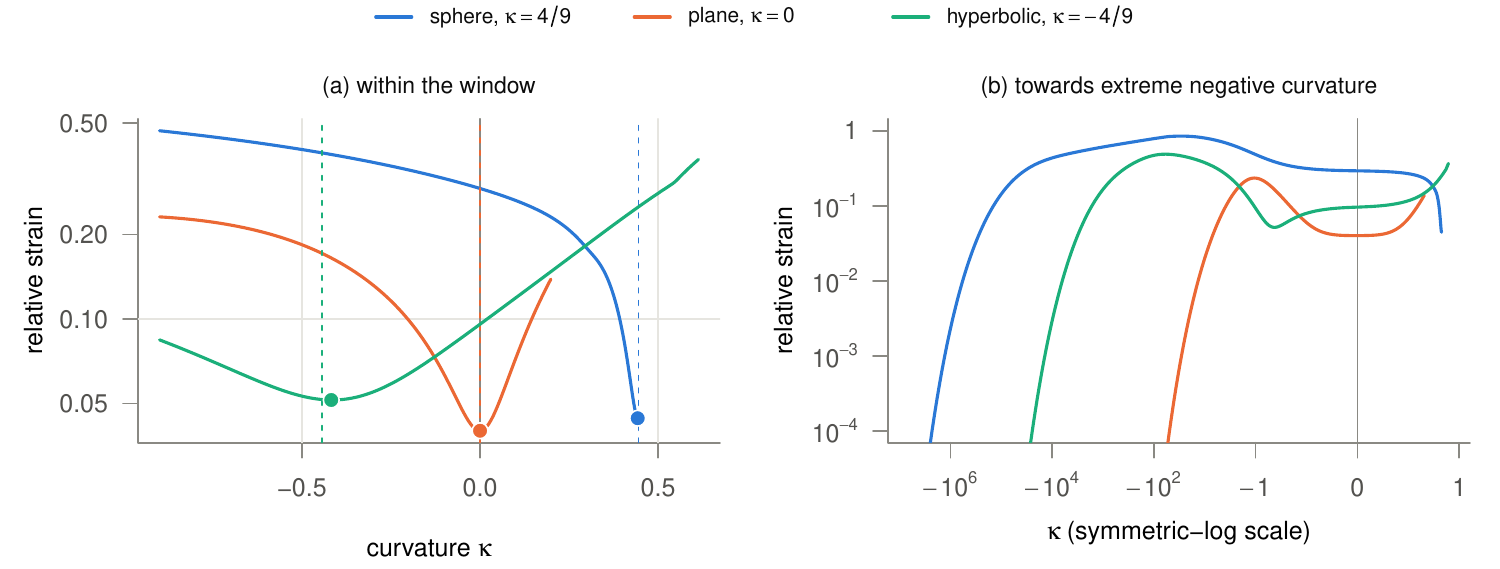}
\caption{Relative strain $\rho(\kappa,2)$ for one simulated replicate of each geometry ($n=60$, $\sigma_{\mathrm{noise}}=0.05$; Section~\ref{sec:simdata}). (a) Within the window, every profile drawn from $\kappa=-0.9$ up to its own limit $0.98\,\pi^2/d_{\max}^2$: dots mark the interior minimisers and dashed lines the true $\kappa$; the profiles are continuous through $\kappa=0$ (Theorem~\ref{thm:cont}). (b) The same three profiles on a symmetric-log scale in $\kappa$ (linear for $|\kappa|<0.01$), over the same positive range as (a): towards extreme negative curvature every profile eventually decreases to $0$, as Proposition~\ref{prop:degenerate} predicts.}
\label{fig:degen}
\end{figure}

\begin{remark}[The limit $\kappa\to-\infty$: degeneracy]
\label{sec:degenerate}

In the following we show that the relative strain $\rho$ eventually collapses to $0$ as $\kappa\to-\infty$. This is important to know so that we can restrict the search for a local minimum to a finite window of curvatures.
\begin{proposition}[Degeneracy as $\kappa\to-\infty$]
\label{prop:degenerate}
If the largest distance is attained by a single pair, then $\rho(\kappa,m)\to0$ as $\kappa\to-\infty$, for every $m\ge1$.
\end{proposition}
The proof is given in Appendix~\ref{app:proofs}.

If several pairs attain the maximum, the same computation can be used to show that $c(\kappa)\Gk(D)\to-\Pi$ with $\Pi$ the $0$--$1$ matrix of all max entries, and $\rho(\kappa,m)$ tends to the relative strain of $-\Pi$, computed as in \eqref{eq:closedL}. 

The curvature score \eqref{cor:score} gives the preferred direction of curvature near $\kappa=0$, but by Proposition~\ref{prop:degenerate} $\rho$ eventually tends to $0$ as $\kappa\to-\infty$. We therefore need to look for a \emph{local} minimiser of $\rho$ on a lower bound of negative curvature and the upper bound for the positive side determined by the diameter of the spherical models, hence $\kappa\in[\kappa_-,\kappa_+)$, with $\kappa_+=\pi^2/d_{\max}^2$ from Theorem~\ref{thm:exact}(a). 
THe lower bound $\kappa_-$ needs to be chosen sensibly e.g. $\sqrt{|\kappa_-|}\,d_{\max}\le c$ for some $c>0$. In our simulations we use $c=4.5$, which is below the threshold for degeneracy and some local minima is observed.

Figure~\ref{fig:degen} illustrate these cases. Within the window (panel (a)) the interior minimisers sit close to the true curvatures; beyond it (panel (b)) every profile, for spherical, planar, hyperbolic and tree data alike, eventually falls to $0$. We use $\kappa_-=-20/d_{\max}^2$, so that $\sqrt{|\kappa|}\,d_{\max}\le4.5$: the radius is at least $d_{\max}/4.5$. In our simulations the true curvatures lie well inside this window.
\end{remark}

In the following section we assume that the appropriate values of $\kappa$ and $m$, and hence the coordinates $\hat X(\hat\kappa,\hat m)$, have been identified. Note that, by definition, for any fixed $\kappa$ the function $m\mapsto\rho(\kappa,m)$ is non-increasing, so the choice of $m$ is a model selection problem. Line~\ref{alg:kd:choose} of Algorithm~\ref{alg:kd} gives three strategies. 


\begin{algorithm}[!htbp]
\caption{Choosing the curvature and the embedding dimension}
\label{alg:kd}
\KwIn{matrix $D^{(2)}=(d_{ij}^2)$ of squared distances; candidate dimensions $m\in\{m_{\min},\dots,m_{\max}\}$; lower end $\kappa_-$ of the window (default $-20/d_{\max}^2$); a rule for choosing $m$}
\KwOut{$(\hat\kappa,\hat m)$, the profiles $\rho(\cdot,m)$ and scores $\dot\rho^{\,2}_m$, and the fitted coordinates $\hat X(\hat\kappa,\hat m)$}
\For{$m=m_{\min},\dots,m_{\max}$}{
 compute the curvature score $\dot\rho^{\,2}_m$ from $B$ \tcp*{eq.~\eqref{cor:score}}
 $\hat\kappa_m\leftarrow$ local minimiser of $\rho(\cdot,m)$, \eqref{eq:closedL}, (if failed on $k<0$ report Prop.~\ref{prop:degenerate})\;
}
choose $\hat m$ from the scree $m\mapsto\rho(\hat\kappa_m,m)$ by one of the rules below (similar to cluster analysis or numbers of PCA)\nllabel{alg:kd:choose}\;
\Indp
(i) \emph{elbow}: the smallest $m$ at which $\rho(\hat\kappa_m,m)-\rho(\hat\kappa_{m+1},m+1)$ falls below a threshold (e.g.\ $1\%$ relative change)\;
(ii) \emph{penalised}: $\hat m=\arg\min_m[\rho(\hat\kappa_m,m)+\gamma m]$ for a weight $\gamma>0$\;
(iii) \emph{joint}: $(\hat\kappa,\hat m)=\arg\min_{\kappa,m}[\rho(\kappa,m)+\gamma m]$\;
\Indm
$\hat\kappa\leftarrow\hat\kappa_{\hat m}$\;
$\hat X\leftarrow\hat X(\hat\kappa,\hat m)$ by the Procedure of Section~\ref{sec:compute} \tcp*{as rows on $M^{\hat m}_{\hat\kappa}$}
\Return{$(\hat\kappa,\hat m,\hat X)$}
\end{algorithm}

Once $\hat m$ is chosen, Part~II reduces the dimension further by a sequence of nested sections, in the spirit of principal component analysis and of principal nested spheres.

\part{Nested decomposition by affine sections}

\section{Nested dimensional reduction by affine sections}
\label{sec:affine}

In this section we develop a unified approach to principal component analysis in $M_\kappa^m$ spaces. It is a generalisation of the principal nested spheres (PNS) and principal nested great spheres of \citet{jung2012pns}. The idea is to find a sequence of nested submanifolds of decreasing dimension that best fit the data in a least-squares or some other penalty sense.
For example, in the case of PNS, the data are fitted by a sequence of nested spheres of decreasing dimension, and the best fitting sphere is found at each step. The process continues until a one-dimensional sphere (circle) is reached. The principal nested spheres are then used to define a low-dimensional representation of the data that captures the main modes of variation while optimally preserving the geometry and the structure of the data.

We extend this idea to $M_\kappa^m$ spaces. The fitted subspaces are \emph{affine sections}, the intersections of $M^m_\kappa$ with an ambient hyperplane $\ip{x}{\nu}_\kappa=c$ in our embeddings in $\R^{m+1}$. On the sphere they are the small spheres of principal nested spheres \citep{jung2012pns,eltzner2018torus}; on the hyperboloid, they are extended similarly to hyperspaces which inherit a similar geometry, of a constant curvature computed below. Also the analogy extends to the closed form expressions for nearest-point projection. This similarly enables us to find the subspace that is optimally aligned with the data, similarly to the PNS case (see \ref{sec:affproj}). 

\subsection{Affine sections and their curvature}
\label{sec:affcurv}

\begin{figure}[!htbp]
\centering
\safeincludegraphics[width=\textwidth]{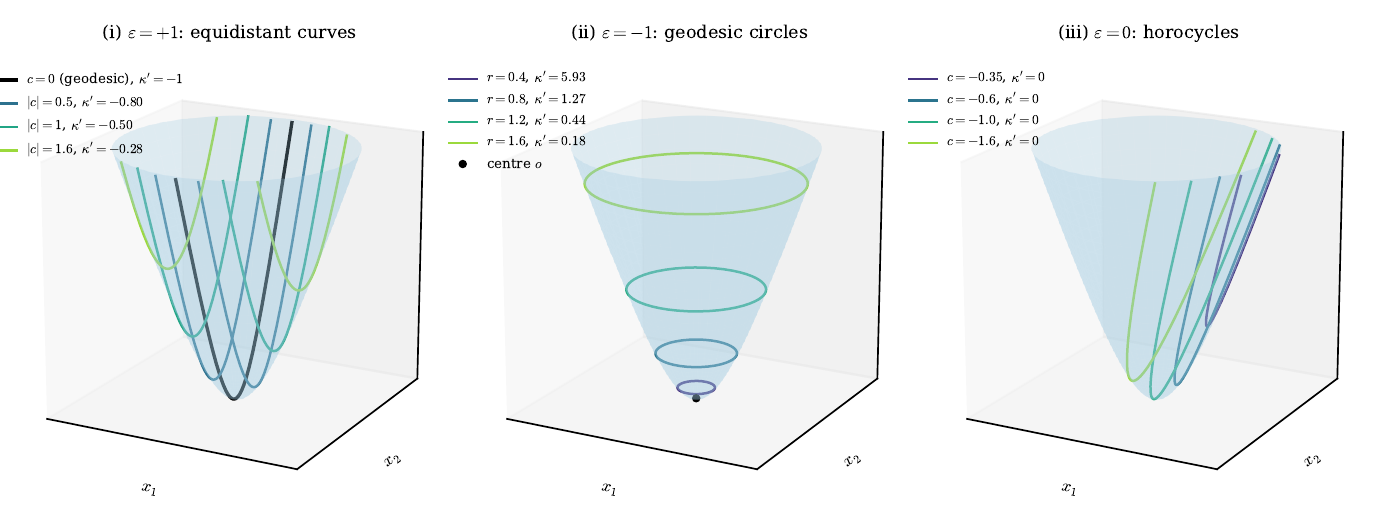}
\caption{Affine sections $\Sigma_{\nu,c}=\mathbb H^2\cap\{\ip{x}{\nu}_\kappa=c\}$ of $M^2_\kappa$ ($\kappa=-1$) by causal type of $\nu$, with induced curvature parameter $\kappa'$. (i) $\ip{\nu}{\nu}_\kappa=1$ (spacelike): equidistant curves of the geodesic $\Sigma_{\nu,0}$, $\kappa'=\kappa/(1-\kappa c^2)\in(\kappa,0)$, as in Proposition~\ref{prop:umbilic}. (ii) $\nu$ timelike: geodesic circles, $\kappa'>0$. (iii) $\nu$ null: horocycles, $\kappa'=0$. Only case~(i) considered in this paper; (ii) and (iii) are shown for comparison.}
\label{fig:affine}
\end{figure}

An affine section is obtained by intersecting $M^m_\kappa$ with an ambient hyperplane that need not pass through the origin. Throughout this section, $\nu$ is a unit spacelike normal (timelike and null normals give geodesic spheres and horospheres, Figure~\ref{fig:affine}; they are not used here),
\[
 \ip{\nu}{\nu}_\kappa=1,
\]
and $c\in\R$ is an offset. Put
\begin{equation}
 \Sigma_{\nu,c}=M^m_\kappa\cap\{x:\ip{x}{\nu}_\kappa=c\} .
 \label{eq:affsection}
\end{equation}

The regularity condition is $1-\kappa c^2>0$. It is automatic for $\kappa<0$ and, on the sphere this coincides with the condition for non empty intersections in~\eqref{eq:affsection}.

The case $c=0$ deserves some special attention here as it corresponds to the totally geodesic hypersurfaces. \label{sec:tg}
  A submanifold $\Sigma\subset M^m_\kappa$ is \emph{totally geodesic} if every geodesic $\gamma$ of $M^m_\kappa$ with $\gamma(0)\in\Sigma$ and $\dot\gamma(0)\in T_{\gamma(0)}\Sigma$ stays in $\Sigma$ 
; equivalently, the geodesics of $\Sigma$ in its induced metric are geodesics of $M^m_\kappa$.
Such subspaces are defined as,
\[
 \Sigma_\nu=\Sigma_{\nu,0}=M^m_\kappa\cap\nu^{\perp},\qquad \ip{\nu}{\nu}_\kappa=1,
\]
where for $\kappa<0$ the condition $\ip{\nu}{\nu}_\kappa=1>0$ says that $\nu$ is spacelike. 

\begin{lemma}[Totally geodesic hypersurfaces]
\label{lem:tg}
Let $\kappa\neq0$, $m\ge2$. 

(a) For $\ip{\nu}{\nu}_\kappa=1$, $\Sigma_\nu$ is a totally geodesic hypersurface of $M^m_\kappa$, isometric to $M^{m-1}_\kappa$. 

(b) Every totally geodesic hypersurface of $M^m_\kappa$ is of this form.
\end{lemma}
The proof is given in Appendix~\ref{app:proofs}.
\begin{figure}[!htbp]
\centering
\safeincludegraphics[width=0.48\textwidth,trim=1.9in 2.1in 0.3in 0.1in,clip]{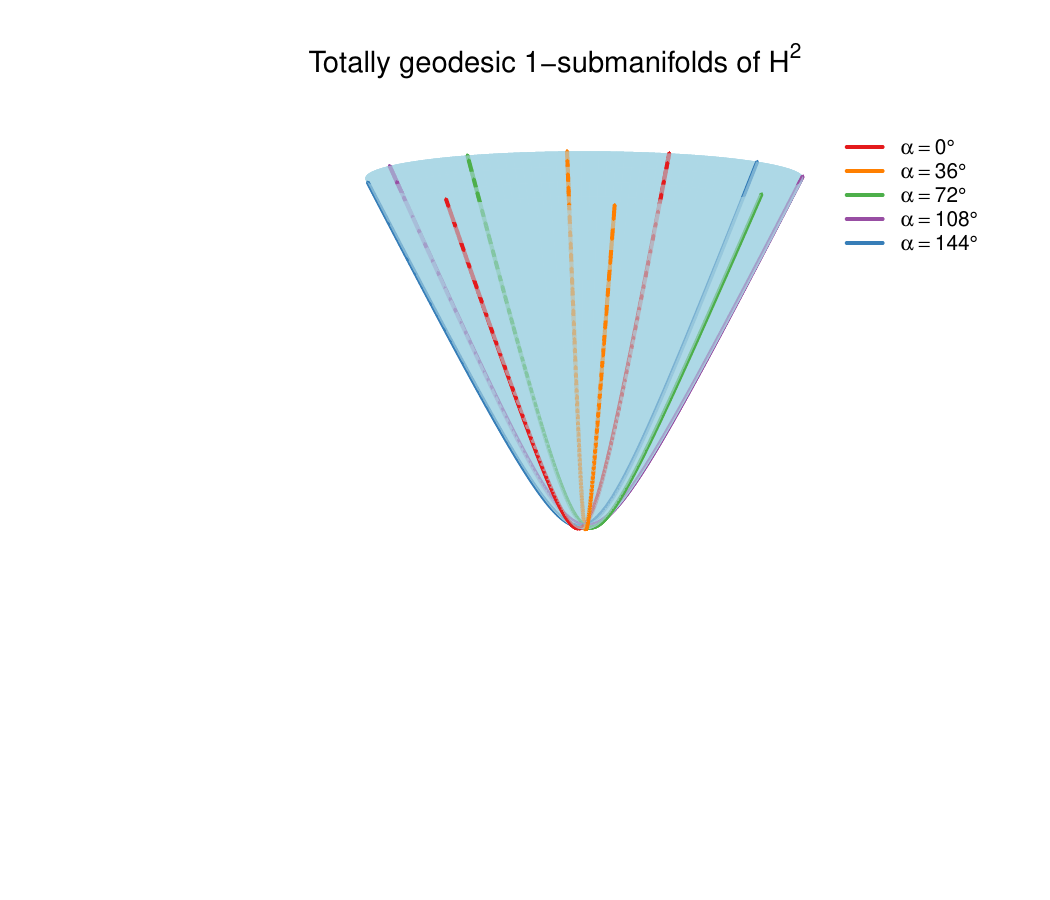}\hfill
\safeincludegraphics[width=0.48\textwidth,page=1]{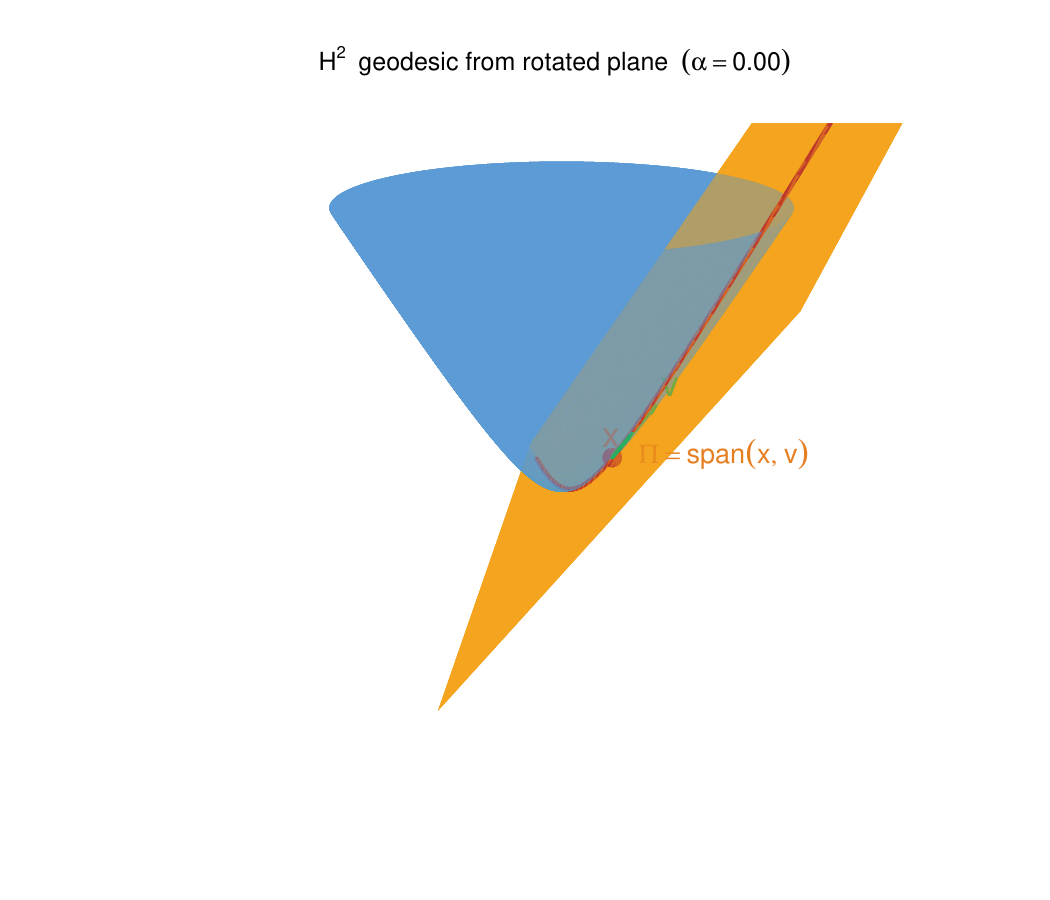}
\caption{Lemma~\ref{lem:tg} for $M^2_\kappa=\mathbb H^2$ ($\kappa<0$). Left: the totally geodesic curves $\Sigma_\nu=\mathbb H^2\cap\nu^\perp$ for $\nu=(0,\cos\alpha,\sin\alpha)$ and several $\alpha$. Right: the geodesic through $x$ with initial direction $\xi$ is the intersection of $\mathbb H^2$ with the plane $\Pi=\mathrm{span}(x,\xi)$ through the origin (part (b)).}
\label{fig:tg}
\end{figure}


In the result above we assumed that in \eqref{eq:affsection} $c=0$, i.e. $\Sigma_{\nu,0}=\Sigma_\nu$.  The in fact these intersections can still preserve the geometry modulo a change of scale (curvature).

\begin{proposition}[Spacelike affine sections and induced curvature]
\label{prop:umbilic}
Let $\ip{\nu}{\nu}_\kappa=1$ and $a_c:=1-\kappa c^2>0$. Put $\Sigma_0:=\Sigma_{\nu,0}$, the totally geodesic section $\Sigma_\nu$ of Lemma~\ref{lem:tg}. Then
\[
 \psi_c:\Sigma_0\longrightarrow\Sigma_{\nu,c},
 \qquad
 \psi_c(y)=\sqrt{a_c}\,y+c\nu,
\]
is a diffeomorphism, and its pullback of the induced metric is
\begin{equation}
 \psi_c^*g_{\Sigma_{\nu,c}}=(1-\kappa c^2)g_{\Sigma_0}.
 \label{eq:metricrescale}
\end{equation}
Consequently, for $m\ge3$, it has sectional curvature
\begin{equation}
 \kappa'=\frac{\kappa}{1-\kappa c^2}.
 \label{eq:kappaprime}
\end{equation}
\end{proposition}

\begin{figure}[!htbp]
\centering
\safeincludegraphics[width=\textwidth]{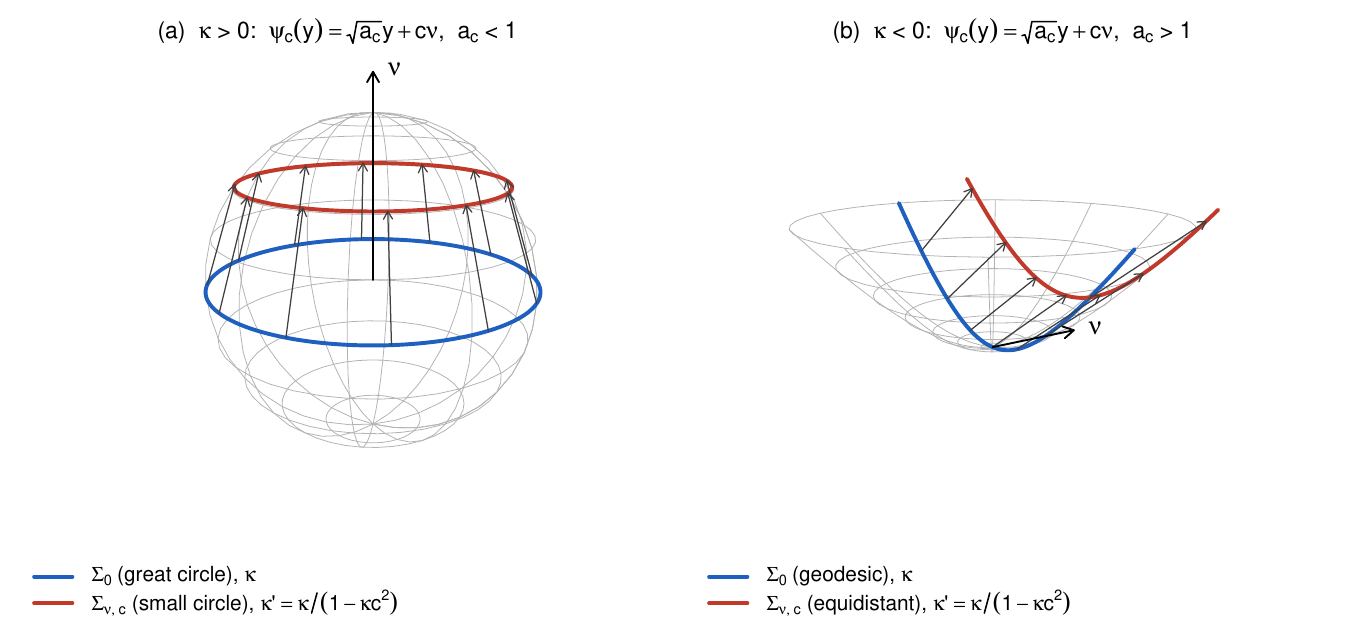}
\caption{The map $\psi_c(y)=\sqrt{a_c}\,y+c\nu$ of Proposition~\ref{prop:umbilic} (arrows) carries the totally geodesic section $\Sigma_0$ (blue) onto $\Sigma_{\nu,c}$ (red), scaling its metric by $a_c=1-\kappa c^2$. (a) $\kappa=1$, $c=0.6$: $a_c<1$, the great circle shrinks to a small circle and the curvature increases, $\kappa'=\kappa/a_c>\kappa$. (b) $\kappa=-1$, $c=0.8$: $a_c>1$, the geodesic is stretched to an equidistant curve and the curvature moves towards $0$, $\kappa'=\kappa/a_c\in(\kappa,0)$.}
\label{fig:rescale}
\end{figure}
The proof is given in Appendix~\ref{app:proofs}.

\subsection{Distance and projection}
\label{sec:affproj}

We recall that the functions of \eqref{eq:CS},
\[
 \Ck(t)=\begin{cases}\cos(\sqrt\kappa\,t),&\kappa>0,\\ \cosh(\sqrt{-\kappa}\,t),&\kappa<0,\end{cases}
 \qquad
 \Sk(t)=\begin{cases}\sin(\sqrt\kappa\,t)/\sqrt\kappa,&\kappa>0,\\ \sinh(\sqrt{-\kappa}\,t)/\sqrt{-\kappa},&\kappa<0,\end{cases}
\]
with $\Ck^2+\kappa\Sk^2=1$, can be used to express the geodesic $\gamma(t)=\Ck(t)\,p+\Sk(t)\,\xi$ from $p\in M^m_\kappa$ in a unit direction $\xi\in T_pM^m_\kappa$ \eqref{eq:geodesic}. If $\Sigma_\nu$ is the totally geodesic section of Lemma~\ref{lem:tg} below and $p\in\Sigma_\nu$, its unit normal at $p$ is $\nu$, and the normal geodesic $\gamma(t)=\Ck(t)p+\Sk(t)\nu$ has $\ip{\gamma(t)}{\nu}_\kappa=\Sk(t)$.  Thus a point $x$ at signed geodesic distance $t$ from $\Sigma_\nu$ has normal coordinate $\ip{x}{\nu}_\kappa=\Sk(t)$. 
The projection of a point $x\in M^m_\kappa$ onto a section is the point of the section that minimises the geodesic distance to $x$. The next proposition shows that it is unique and gives it in closed form related to the signed geodesic distance, first for $c=0$ and then for any offset.

\begin{proposition}[Distance and projection]
\label{prop:affproj}
Let $x\in M^m_\kappa$, $\ip{\nu}{\nu}_\kappa=1$, and $1-\kappa c^2>0$. Write $h=\ip{x}{\nu}_\kappa$.
\begin{enumerate}
\item[\rm(i)] ($c=0$) $|h|=\Sk\big(d_\kappa(x,\Sigma_\nu)\big)$, and the nearest-point projection onto $\Sigma_\nu$ is
\begin{equation}
 \pi_\nu(x)=\frac{x-h\,\nu}{\sqrt{1-\kappa\,h^2}}\qquad(\kappa\in\R),
 \label{eq:proj}
\end{equation}
which for $\kappa=0$ is the orthogonal projection onto the hyperplane.
\item[\rm(ii)] (any $c$)
\begin{equation}
 d_\kappa(x,\Sigma_{\nu,c})=\big|\Skinv(h)-\Skinv(c)\big|,
 \qquad
 \pi_{\nu,c}(x)=\sqrt{1-\kappa c^2}\;\pi_\nu(x)+c\nu,
 \label{eq:affproj1}
\end{equation}
where $\Skinv$ is the inverse of $\Sk$.
\end{enumerate}
We call $t=\Skinv(h)$ the signed geodesic distance of $x$ to $\Sigma_\nu$: $|t|=d_\kappa(x,\Sigma_\nu)$ is the geodesic distance, and the sign of $t$ is that of $\ip{x}{\nu}_\kappa$, i.e.\ the side of $\Sigma_\nu$ on which $x$ lies.
\end{proposition}
The proof is given in Appendix~\ref{app:proofs}.

\subsection{Fitting a section}
\label{sec:afffit}
Let $x_1,\ldots,x_n\in M^m_\kappa$ ($\kappa\neq0$), for example the fitted coordinates $\hat X(\kappa,m)$, with $m=\hat m$, and let $X\in\R^{n\times(m+1)}$ have rows $x_i$. 
For such a sample we fit $(\nu,c)$ by least squares in the ambient coordinate $\ip{x_i}{\nu}_\kappa$, which by Proposition~\ref{prop:affproj} is $\Sk$ of the signed geodesic distance to $\Sigma_\nu$. 

\begin{proposition}[Fitting an affine section]
\label{prop:affine}
Let $x_1,\ldots,x_n\in M^m_\kappa$, with mean $\bar x$ and $S=\sum_i(x_i-\bar x)(x_i-\bar x)^\top\succ0$ (the $x_i$ do not all lie on one affine section), and let
$F_{\mathrm{aff}}(\nu,c)=\sum_i(\ip{x_i}{\nu}_\kappa-c)^2$.
\begin{enumerate}
\item[\rm(i)] For fixed $\nu$, $F_{\mathrm{aff}}$ is minimised at $c^\ast(\nu)=\ip{\bar x}{\nu}_\kappa$, with $F_{\mathrm{aff}}(\nu,c^\ast(\nu))=\nu^\top\eta_\kappa S\eta_\kappa\,\nu$.
\item[\rm(ii)] On $\{\ip{\nu}{\nu}_\kappa=1\}$, $\nu^\top\eta_\kappa S\eta_\kappa\,\nu$ is minimised by the eigenvector $\hat\nu$ of the smallest positive eigenvalue $\hat\theta$ of $S\eta_\kappa$, with value $\hat\theta$.
\end{enumerate}
Hence the minimiser over $c\in\R$ and $\ip{\nu}{\nu}_\kappa=1$ is $S\eta_\kappa\hat\nu=\hat\theta\hat\nu$, $\hat c=\ip{\bar x}{\hat\nu}_\kappa$, and $F_{\mathrm{aff}}(\hat\nu,\hat c)=\hat\theta$.
\end{proposition}
The proof is given in Appendix~\ref{app:proofs}.

As $\kappa\to0$ the nested decomposition tends to nested PCA as the geometry approaches the Euclidean limit.

\paragraph{The case $c=0$: $\kappa$-PCA.}
\label{sec:kpca}
\label{sec:relaxed}
Fixing $c=0$ fits the best totally geodesic section. The criterion is then exactly a sum of $\Sk$ of distances, the eigenproblem uses the uncentred $X^\top X$ in place of $S$, and the two criteria differ by a mean term.

\begin{proposition}[The case $c=0$: totally geodesic fit]
\label{prop:kpca}
\begin{enumerate}
\item[\rm(i)] The criterion is
$$F(\nu)=F_{\mathrm{aff}}(\nu,0)=\sum_i\Sk\big(d_\kappa(x_i,\Sigma_\nu)\big)^2=\nu^\top\eta_\kappa X^\top X\eta_\kappa\,\nu.$$
\item[\rm(ii)] $\nu$ is critical for $F$ on $\{\ip{\nu}{\nu}_\kappa=1\}$ iff it satisfies the eigenvector equation $X^\top X\eta_\kappa\,\nu=\theta\nu$, and then $F(\nu)=\theta$.
If $X^\top X\succ0$, the minimiser is the eigenvector of the \emph{smallest positive} eigenvalue $\hat\theta$ of $X^\top X\eta_\kappa$.
\item[\rm(iii)] Since $X^\top X=n\,\bar x\bar x^\top+S$, 
\begin{equation}
 F(\nu)=n\,\ip{\bar x}{\nu}_\kappa^2+F_{\mathrm{aff}}(\nu,\ip{\bar x}{\nu}_\kappa).
 \label{eq:Hsplit}
\end{equation}
\end{enumerate}
\end{proposition}
The proof is given in Appendix~\ref{app:proofs}.
By \eqref{eq:Hsplit}, minimising $F(\hat\nu)$ is inferior to $F_{\mathrm{aff}}$ as due to presence of the product involving the mean term, and $\hat c=\ip{\bar x}{\hat\nu}_\kappa$.
For fixed $\kappa\neq0$, parts (i)--(ii) of Proposition~\ref{prop:kpca} coincide with the space-form PCA of \citet{tabaghi2024sfpca}, whose optimal geodesic subspaces are likewise nested, and for $\kappa>0$ with the great-subsphere version of principal nested spheres \citep{jung2012pns}. What is added here is one formulation valid for all $\kappa$, its continuity through $\kappa=0$ via PCA with curvature estimation of Section~\ref{sec:profile}.

\subsection{Sequential decompositions}
\label{sec:cascade}
Given some the datat points $x_1,\ldots,x_n\in M^m_\kappa$, the we can fit recursively (fit $(\nu,c)$, project, identify the section with a space form one dimension lower, repeat) gives a nested sequence. 
\begin{remark}[Curvature along the cascade]
\label{rem:affcost}

According to proposition~\ref{prop:umbilic} each affine subspace changes the curvature, by:
\begin{equation}
 (\kappa,m)\ \longmapsto\ \left(\frac{\kappa}{1-\kappa c^2},\ m-1\right),
 \label{eq:stagecurv}
\end{equation}
(with $m$ the current dimension), so the curvature is not one number along the decomposition but a non-decreasing, sign-preserving trajectory: negative curvature moves towards $0$ and positive curvature remains positive. The totally geodesic cascade of Section~\ref{sec:kpca} is the case $c=0$, the only one that keeps $\kappa$ fixed.
\end{remark}

With $c\equiv0$ it is $M^m_\kappa\supset M^{m-1}_\kappa\supset\cdots\supset M^1_\kappa$ as the curvature remains constant; with a free offset the curvature changes from stage to stage.


\begin{remark}[The exact criterion]
\label{rem:exact}
The relaxed criterion is not the sum of squared geodesic distances
\begin{equation}
 F_{\mathrm{ex}}(\nu,c)=\sum_id_\kappa(x_i,\Sigma_{\nu,c})^2 .
 \label{eq:Fex}
\end{equation}
With $t_i=\Skinv(h_i)$ and $t_0=\Skinv(c)$, Proposition~\ref{prop:affproj} gives
$F_{\mathrm{aff}}(\nu,c)=\sum_i\big(\Sk(t_i)-\Sk(t_0)\big)^2$ and $F_{\mathrm{ex}}(\nu,c)=\sum_i(t_i-t_0)^2$; as $\Sk(t)=t+O(t^3)$, the two criteria agree up to terms of order $t^3$ of residuals 
\begin{equation}
 c^\ast(\nu)=\Sk(\bar t),\qquad \bar t=\frac1n\sum_{i=1}^n\Skinv(h_i),
 \label{eq:offset}
\end{equation}
by least squares in $t_0$; the normal $\nu$ has no closed form and is found numerically, for example by Riemannian gradient descent on $\{\ip{\nu}{\nu}_\kappa=1\}$, a good start can be the minimiser of Proposition~\ref{prop:affine} (or Proposition~\ref{prop:kpca}(ii) if $c\equiv0$).
\end{remark}

\newpage
\subsection{Is the offset needed? A test for $c=0$ versus $c\neq0$}
\label{sec:offsettest}

The choice between $c\equiv0$ is in fact a modelling decision for each step. In this section we address the question of whether the data at a given iteration genuinely support the presence of a projection to $\Sigma_{\nu,c}$ for $c\neq0$.
The tests proposed there are not tests of the offset, however. \citet[Section~2.4]{eltzner2018torus} model the spherical distance $r_i=d_\kappa(p,x_i)$ of each point to the centre $p$ of the fitted small sphere (in our notation $\kappa=1$, $p=\nu$ and $r_i=\pi/2-t_i$) by a folded normal density,
\[
 F(r;\rho,\sigma)=\frac{1}{\sqrt{2\pi}\,\sigma}\Big(e^{-(r-\rho\sigma)^2/2\sigma^2}+e^{-(r+\rho\sigma)^2/2\sigma^2}\Big),\qquad r\ge0,
\]
multiplied by the volume factor $\sin^{m-1}r$ and normalised numerically. For large $\rho$ this is a ring of radius $\rho\sigma$ about $p$; for small $\rho$ it is a cluster at $p$. They test $H_0:\rho=1$, a dense cluster about $p$, against $\rho>1$, a ring, by the likelihood ratio statistic, calibrated by $\chi^2_1$ through Wilks' theorem as $n\to\infty$; when $\hat\rho<1$ the small sphere is rejected without a test. 
Their null is thus a cluster at the centre of the small sphere. 


In our setting, we consider the case for the hyperbolic space and set the null as $H_0: c=0$. 
\begin{proposition}[Testing the offset on the hyperbolic space]
\label{prop:offsettest}
Let $\kappa<0$ and $n\ge2$. Fix $\nu$ with $\ip\nu\nu_\kappa=+1$ and let $t_i=\Skinv(h_i)$, $h_i=\ip{x_i}\nu_\kappa$, $i=1,\dots,n$, as in \eqref{eq:offset}. Suppose $t_i=\mu+\sigma Z_i$ with $\sigma>0$ and $Z_i$ iid $N(0,1)$, where $\mu$ corresponds to $c$ by $c=\Sk(\mu)$. Since $F_{\mathrm{ex}}(\nu,c)=\sum_i(t_i-\Skinv(c))^2$, the sum-of-squares identity $\sum_it_i^2=\sum_i(t_i-\bar t)^2+n\bar t^2$ gives, exactly (no distributional assumption needed for this part),
\[
F_{\mathrm{ex}}(\nu,0)-F_{\mathrm{ex}}(\nu,c^\ast)=n\bar t^2.
\]
Under $H_0:\mu=0$ (i.e.\ $c=0$),
\begin{equation}
\mathcal F=(n-1)\,\frac{F_{\mathrm{ex}}(\nu,0)-F_{\mathrm{ex}}(\nu,c^\ast)}{F_{\mathrm{ex}}(\nu,c^\ast)}\ \sim\ F_{1,n-1},
\label{eq:offsettest}
\end{equation}
exactly, not merely asymptotically. We write $\mathcal F$ for the statistic, to keep $F$ for the criterion of Proposition~\ref{prop:kpca}.
\end{proposition}
The proof is given in Appendix~\ref{app:proofs}.

Figure~\ref{fig:offsettest} illustrates the test on simulated data. On $\mathbb H^2$ the points form a band about an equidistant curve of a geodesic $\Sigma_{\nu,0}$, with signed geodesic distances $t_i\sim N(\mu,\sigma^2)$, $\mu\neq0$; the test is then the one-sample $t$-test of $\mu=0$ on the $t_i$, equivalently the $F_{1,n-1}$ test \eqref{eq:offsettest}, and it rejects $c=0$. \chg{On $S^2$ the $t_i$ are bounded, $|t_i|\le\pi/2$, so the Gaussian model, and with it the $F_{1,n-1}$ law, is only approximate, accurate when $\sigma\ll\pi/2$.} 

\begin{figure}[!htbp]  
\centering
\safeincludegraphics[width=0.95\textwidth]{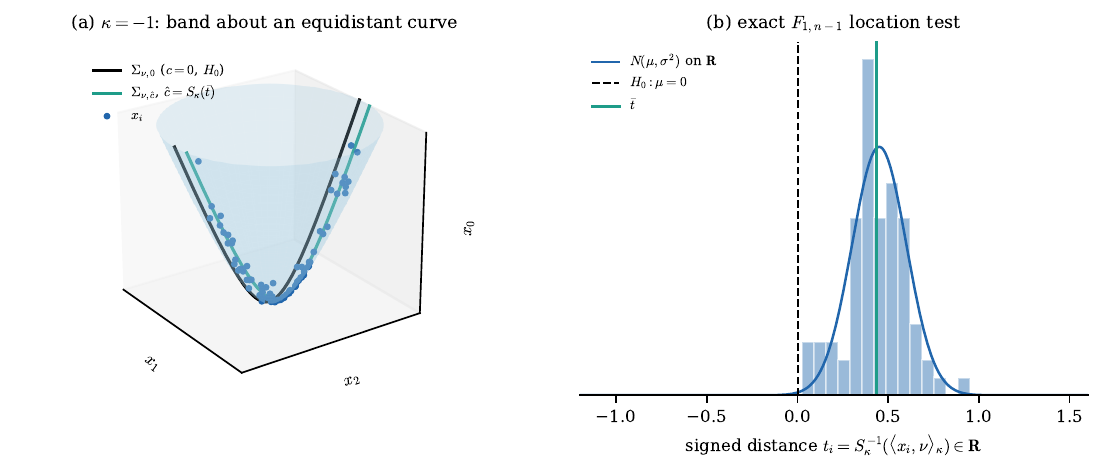}
\caption{The offset test of Proposition~\ref{prop:offsettest}. (a) On $\mathbb H^2$ ($\kappa=-1$) the data form a band about an equidistant curve $\Sigma_{\nu,\hat c}$ of the geodesic $\Sigma_{\nu,0}$; equidistant curves have no centre, so the offset is a pure location in the normal coordinate. (b) The signed geodesic distances $t_i$ range over all of $\R$, the Gaussian model has the right support, and $H_0:\mu=0$ is tested exactly by $F_{1,n-1}$.}
\label{fig:offsettest}
\end{figure}

\subsection{The complete pipeline: from a distance matrix to a plot}
\label{sec:pipeline}

Algorithm~\ref{alg:pipeline} assembles Sections~\ref{sec:profile}--\ref{sec:affine} into one procedure. 
Just as in principal component analysis, we record the proportion of variation reduced by this dimension reduction in such  a way that it can be easily interpreted. 
For example we can use this
\begin{equation}
 r=100\,\frac{|\hat\theta|}{\sum_j|\theta_j|}\ \% ,
 \label{eq:stagepct}
\end{equation}
an analogue of $1-\rho(\hat\kappa,m)^2$ read off the eigenproblem already solved for $\nu$.

For negative curvature display at $m_\ast=2$, a point $x=(x^{(0)},\tilde x)$ of $M^2_\kappa$ is mapped to the plane by
\begin{equation}
 \phi_\kappa(x)=\frac{\sqrt{|\kappa|}\,\tilde x}{1+\sqrt{|\kappa|}\,x^{(0)}}\in\R^2 ,
 \qquad \phi_0(x)=x ,
 \label{eq:stereo}
\end{equation}
the conformal map to the Poincar\'e disc for $\kappa<0$ and the stereographic projection from the antipode for $\kappa>0$.

\begin{algorithm}[!htbp]
\caption{Joint curvature--dimension selection and decomposition to $m_\ast$}
\label{alg:pipeline}
\KwIn{matrix $D^{(2)}=(d_{ij}^2)$ of squared distances; candidate dimensions $m\in\{m_{\min},\dots,m_{\max}\}$; window $[\kappa_-,\kappa_+)$; target dimension $m_\ast\ge1$ (e.g.\ $2$, for a plot); at each cascade stage, choice of $c\equiv0$ or a free spacelike offset, and relaxed or exact fit}
\KwOut{$(\hat\kappa,\hat m)$; the full record $(\nu_k,c_k,\hat\theta_k,\kappa_k,r_k)_k$ of every stage; a configuration on $M^{m_\ast}_{\kappa_{\mathrm{final}}}$, plotted if $m_\ast=2$; the trajectories $(\kappa_k)_k$ and $(r_k)_k$, plotted}
\tcp{select curvature and dimension, and embed}
$(\hat\kappa,\hat m,X)\leftarrow$ Algorithm~\ref{alg:kd} \tcp*{rows of $X$ on $M^{\hat m}_{\hat\kappa}$}
\tcp{cascade down to $m_\ast$}
$\kappa\leftarrow\hat\kappa$; $m\leftarrow\hat m$\;
\While{$m>m_\ast$}{
 choose the section type: $c\equiv0$ or a free spacelike offset (optionally by the test of Proposition~\ref{prop:offsettest})\;
 reduce the dimension by one and 
\textbf{record} $(\nu,c,\hat\theta,\kappa'\leftarrow\kappa/(1-\kappa c^2),r)$\;
 $\kappa\leftarrow\kappa'$; $m\leftarrow m-1$\;
}
$\kappa_{\mathrm{final}}\leftarrow\kappa$\;
visually display the curvature trajectory $(\kappa_k)_k$ and the per-stage $r_k$.

\If{$m_\ast=2$}{
 plot $\phi_{\kappa_{\mathrm{final}}}(x_i)\in\R^2$ for each row $x_i$ of $X$, by \eqref{eq:stereo}\;
}
\Return{$(\hat\kappa,\hat m)$, the full record $(\nu_k,c_k,\hat\theta_k,\kappa_k,r_k)_k$, $(X,\kappa_{\mathrm{final}})$}
\end{algorithm}

\part*{Illustrations and discussion}

\section{Numerical illustrations}
\label{sec:numerics}

We illustrate the procedure on simulated data from the three geometries, where the true curvature is known, and on gene trees from baboon genomes (Section~\ref{sec:application}).

\subsection{Simulated data}
\label{sec:simdata}

\paragraph{Design of the simulations.} All simulated examples in this section use the same generating models, listed in Table~\ref{tab:simdesign} together with what is estimated, the number of replicates and the script of the companion code that reproduces each table and figure (all with \texttt{set.seed(2026)}).

\begin{table}[!htbp]
\centering
\footnotesize
\setlength{\tabcolsep}{3pt}
\begin{tabular}{@{}p{0.17\textwidth}p{0.25\textwidth}p{0.22\textwidth}p{0.16\textwidth}p{0.14\textwidth}@{}}
\toprule
experiment & data ($n=60$) & estimated & replicates & script\\
\midrule
Table~\ref{tab:sim} & $S^2$, $\R^2$, $\mathbb H^2$; $\sigma_{\mathrm{noise}}\in\{0.02,0.05,0.10\}$ & $\hat\kappa$, sign of $\dot\rho^{\,2}_2$ & $100$ per cell & \texttt{run\_all.R}\\
Table~\ref{tab:dim}, Fig.~\ref{fig:degen} & as above, $\sigma_{\mathrm{noise}}=0.05$ & $\hat\kappa_m$, $\rho(\hat\kappa_m,m)$, $m\le5$ & $1$ & \texttt{run\_all.R}\\
Table~\ref{tab:cascade}, Fig.~\ref{fig:cascade} & $\mathbb H^4$, two dominant directions, $\sigma_{\mathrm{noise}}=0.05$ & $\hat m$, $\hat\kappa_{\hat m}$, cascade to $m=2$ & $1$ & \texttt{cascade\_fig.py}\\
\bottomrule
\end{tabular}
\caption{The simulation experiments. Generating models as in the paragraph \emph{Model} below unless stated; $\hat\kappa$ is always the interior minimiser of $\rho(\cdot,m)$ on the default window (Algorithm~\ref{alg:kd}).}
\label{tab:simdesign}
\end{table}

\paragraph{Simulated Models} For each geometry we draw $n=60$ points $x_i\in M^2_\kappa$: on $S^2$ of radius $1.5$, uniformly on the unit sphere restricted
 then scaled by $1.5$; on $\R^2$ from $N(0,1.2^2I)$; on $\mathbb H^2$ of radius $1.5$, by drawing $y_i\sim N(0,0.9^2I)$, setting $x_i=1.5\,\big(\sqrt{1+\lVert y_i\rVert^2},\,y_i\big)$ on the hyperboloid, so that the space coordinates are $y_i\sim N(0,1.35^2I)$. Thus $\kappa\in\{4/9,0,-4/9\}$. The observed distances are $d_{ij}=d_\kappa(x_i,x_j)+\xi_{ij}$ with $\xi_{ij}=\xi_{ji}=(e_{ij}+e_{ji})/2$, $e_{ij}\sim N(0,\sigma^2_{\mathrm{noise}})$ independent, so that the noise on each distance has standard deviation $\sigma_{\mathrm{noise}}/\sqrt2$; negative values are set to $0$ and $d_{ii}=0$, $\sigma_{\mathrm{noise}}\in\{0.02,0.05,0.10\}$, and $D^{(2)}=(d_{ij}^2)$. In each of 100 replicates we compute the interior minimiser $\hat\kappa$ of $\rho(\cdot,2)$ on the default window, found on a grid search 
and the curvature score $\dot\rho^{\,2}_{2}$ of \eqref{cor:score} (Table~\ref{tab:sim}); for one replicate at $\sigma_{\mathrm{noise}}=0.05$ we also compute $\hat\kappa_m$ and $\rho(\hat\kappa_m,m)$ for $m=1,\dots,5$ (Table~\ref{tab:dim}). Figure~\ref{fig:degen}(a) shows the profiles of one replicate at $\sigma_{\mathrm{noise}}=0.05$.

\begin{table}[!htbp]
\centering
\small
\begin{tabular}{@{}lcccc@{}}
\toprule
geometry (true $\kappa$) & noise s.d. $\sigma_{\mathrm{noise}}$ & mean $\hat\kappa$ & sd $\hat\kappa$ & score points toward truth\\
\midrule
sphere ($0.444$) & 0.02 & 0.4443 & 0.0003 & 100\%\\
 & 0.05 & 0.4434 & 0.0013 & 100\%\\
 & 0.10 & 0.4389 & 0.0048 & 100\%\\
plane ($0$) & 0.02 & 0.0001 & 0.0012 & 56\% ($\dot\rho^{\,2}_{2}<0$)\\
 & 0.05 & $-0.0014$ & 0.0033 & 32\% ($\dot\rho^{\,2}_{2}<0$)\\
 & 0.10 & $-0.0023$ & 0.0079 & 40\% ($\dot\rho^{\,2}_{2}<0$)\\
hyperbolic ($-0.444$) & 0.02 & $-0.4426$ & 0.0044 & 100\%\\
 & 0.05 & $-0.4311$ & 0.0120 & 100\%\\
 & 0.10 & $-0.3944$ & 0.0267 & 100\%\\
\bottomrule
\end{tabular}
\caption{Curvature recovery by the interior minimiser of $\rho(\cdot,2)$ (100 replicates, $n=60$). For curved data, the last column is the percentage whose score points toward the true curvature: $\dot\rho^{\,2}_{2}<0$ for the sphere and $\dot\rho^{\,2}_{2}>0$ for the hyperbolic branch. For the plane, it is only the descriptive percentage with $\dot\rho^{\,2}_{2}<0$.}
\label{tab:sim}
\end{table}

\paragraph{Results}
(i) As seen from Table~\ref{tab:sim}, when the estimation of the curvature is performed  at the correct dimension, the minimiser of $\rho$ recovers $\kappa$ with little bias. Some bias is more pronounced for hyperbolic data with higher noise levels ($\sigma_{\mathrm{noise}}=0.10$ there) with magnitude baised downwards.
(ii) For the $\kappa\ne 0$ case, the derivative $\dot\rho^{\,2}_{m}$ is computed first; it reliably indicates the curvature sign.

(iii) For flat data, $\hat\kappa$ seems to be reliably close to $0$, while the sihn of $\dot\rho^{\,2}_{m}$ with not much noticeable bias.
Some special care is required in interpreting the results for nearly flat data.
(iv) Determining the correct $m$  using the the elbow of $m\mapsto\rho(\hat\kappa_m,m)$ sems to work well both for the correct dimension and for the correct curvature estimated (see~Table~\ref{tab:dim}: the elbow is at the true $m=2$ in all three geometries). Below the elbow $|\hat\kappa_m|$ is inflated; above it, extra dimensions absorb curvature and $\hat\kappa_m$ moves towards $0$ on the hyperbolic branch. In neither case does the sign change.

\begin{table}[!htbp]
\centering
\footnotesize
\setlength{\tabcolsep}{4pt}
\begin{tabular}{@{}lccccc@{}}
\toprule
 $\rho(\hat\kappa_m,m)$ / $\hat\kappa_m$ & $m=1$ & $m=2$ & $m=3$ & $m=4$ & $m=5$\\
\midrule
sphere & 0.571 / 0.465 & 0.044 / 0.444 & 0.042 / 0.444 & 0.040 / 0.444 & 0.039 / 0.444\\
plane & 0.608 / $-0.034$ & 0.039 / $-0.005$ & 0.038 / $-0.005$ & 0.036 / $-0.005$ & 0.035 / $-0.005$\\
hyperbolic & 0.469 / $-0.966$ & 0.050 / $-0.428$ & 0.047 / $-0.419$ & 0.045 / $-0.416$ & 0.044 / $-0.415$\\
\bottomrule
\end{tabular}
\caption{Curvature-adjusted scree: relative strain at the fitted curvature, and the fitted curvature, by dimension ($\sigma_{\mathrm{noise}}=0.05$).}
\label{tab:dim}
\end{table}

\subsection{Nested decomposition to two dimensions}
\label{sec:cascadenum}

\begin{figure}[!htbp]
\centering
\safeincludegraphics[width=\textwidth]{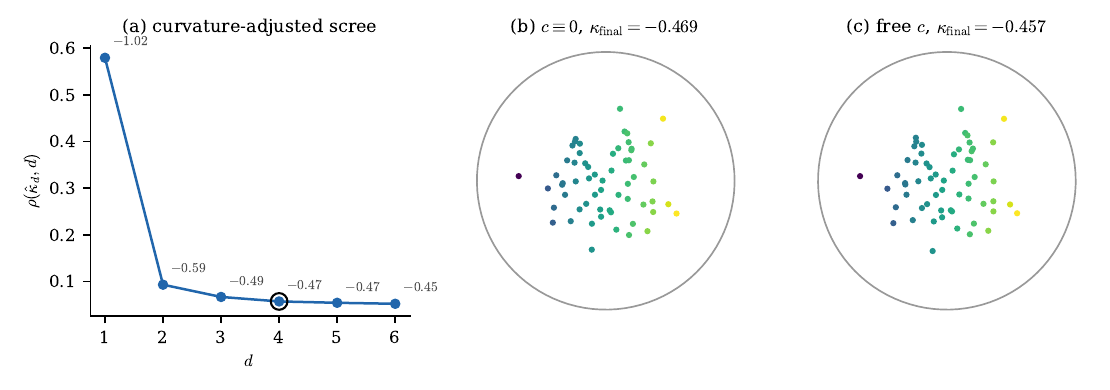}
\caption{Algorithm~\ref{alg:pipeline} on simulated data from $\mathbb H^4$ ($\kappa=-4/9$, $n=60$). (a) Curvature-adjusted scree, with $\hat\kappa_m$ printed at each point and the selected $\hat m=4$ circled. (b, c) Final two-dimensional configurations after the cascade with $c\equiv0$ and with a free offset, in the Poincar\'e disc; colour encodes the first simulated coordinate.}
\label{fig:cascade}
\end{figure}

\paragraph{Model.} $n=60$ points on $\mathbb H^4$ of radius $1.5$ ($\kappa=-4/9$) given by $x_i=\big(\sqrt{1.5^2+\lVert y_i\rVert^2},\,y_i\big)\in\R^{1,4}$, so that $(x_i^{(0)})^2-\lVert y_i\rVert^2=1.5^2$, i.e.\ $\langle x_i,x_i\rangle_\kappa=1/\kappa$ with $\kappa=-1/1.5^2$, where\[ y_i\sim N\big(0,\operatorname{diag}(0.9^2,0.9^2,0.35^2,0.2^2)\big): \] two dominant and two minor directions. Distances carry the same symmetric Gaussian noise as in the previous model, $\sigma_{\mathrm{noise}}=0.05$; one sample is shown. We run Algorithm~\ref{alg:pipeline}: the scree (Figure~\ref{fig:cascade}(a)) selects $\hat m$ as the first $m$ with a drop in $\rho$ below $10\%$, giving $\hat m=4$ and $\hat\kappa_4=-0.469$; the cascade then reduces to $m_\ast=2$, once with totally geodesic stages ($c\equiv0$) and once cosen as proposed. (Table~\ref{tab:cascade}).

\begin{table}[!htbp]
\centering
\small
\begin{tabular}{@{}llccccc@{}}
\toprule
model & stage & $c$ & $\kappa_k$ & $F_{\mathrm{aff}}=\hat\theta$ & $r_k$ (\%) & $\mathcal F$\\
\midrule
$c\equiv0$ & $4\to3$ & $0$ & $-0.469$ & $2.987$ & $0.77$ & $0.0$\\
 & $3\to2$ & $0$ & $-0.469$ & $5.578$ & $1.48$ & $0.2$\\
free $c$ & $4\to3$ & $-0.039$ & $-0.469$ & $2.981$ & $2.06$ & $1.8$\\
 & $3\to2$ & $-0.241$ & $-0.457$ & $5.302$ & $3.84$ & $39.2$\\
\bottomrule
\end{tabular}

\caption{Cascade from $\hat m=4$ to $m_\ast=2$ on simulated hyperbolic data: fitted offset, induced curvature after the stage, relaxed criterion, discarded share $r_k$ of \eqref{eq:stagepct}, and the offset statistic of Proposition~\ref{prop:offsettest} evaluated at the fitted $\nu$.}
\label{tab:cascade}
\end{table}

\paragraph{What this means for the user.}
(i) The scree keeps the two minor directions ($\hat m=4$); the cascade, not the scree, is the tool for reducing to a displayable dimension.
(ii) With $c\equiv0$ every stage keeps the fitted curvature $\hat\kappa$, so the two-dimensional picture is a totally geodesic section of the fitted space.
(iii) A free offset is used only where the data ask for it: negligible at the first stage ($c=-0.039$, $\mathcal F=1.8$), substantial at the second ($c=-0.241$, $\mathcal F=39.2$ against $F_{1,59;0.95}\approx4.00$). It lowers the criterion at each stage but moves the induced curvature towards $0$ ($-0.469\to-0.457$, as Remark~\ref{rem:affcost} predicts), so the curvature of the final picture is no longer $\hat\kappa$. Because $\nu$ is fitted to the same points, $\mathcal F$ is descriptive, not an exact test, and $r_k$ is comparable within one model only.
(iv) The two final configurations, displayed in the Poincar\'e disc by \eqref{eq:stereo} and rotated by orthogonal Procrustes onto the first two simulated coordinates, are almost identical (Figure~\ref{fig:cascade}(b,c)). For display either choice is adequate; the offset matters when the curvature of the reduced space is itself of interest.

\subsection{Application: gene-tree variation in baboons}
\label{sec:application}

To illustrate the method we use a subset of the baboon data of \citet{sorensen2023baboons}.\footnote{The data set was provided by the Deutsches Primatenzentrum (DPZ) in G\"ottingen and was previously analysed by \citet{sorensen2023baboons}; see also \citet{lammers2024}.} Eight genomes (six baboon species, with western and eastern yellow baboons separate, and a gelada as outgroup) give one tree per chromosome, the Fr\'echet medoid of its window trees in BHV tree space \citep{billera2001}, and $D$ holds the BHV distances between these $n=20$ trees.

\begin{figure}[!htbp]
\centering
\safeincludegraphics[width=\textwidth]{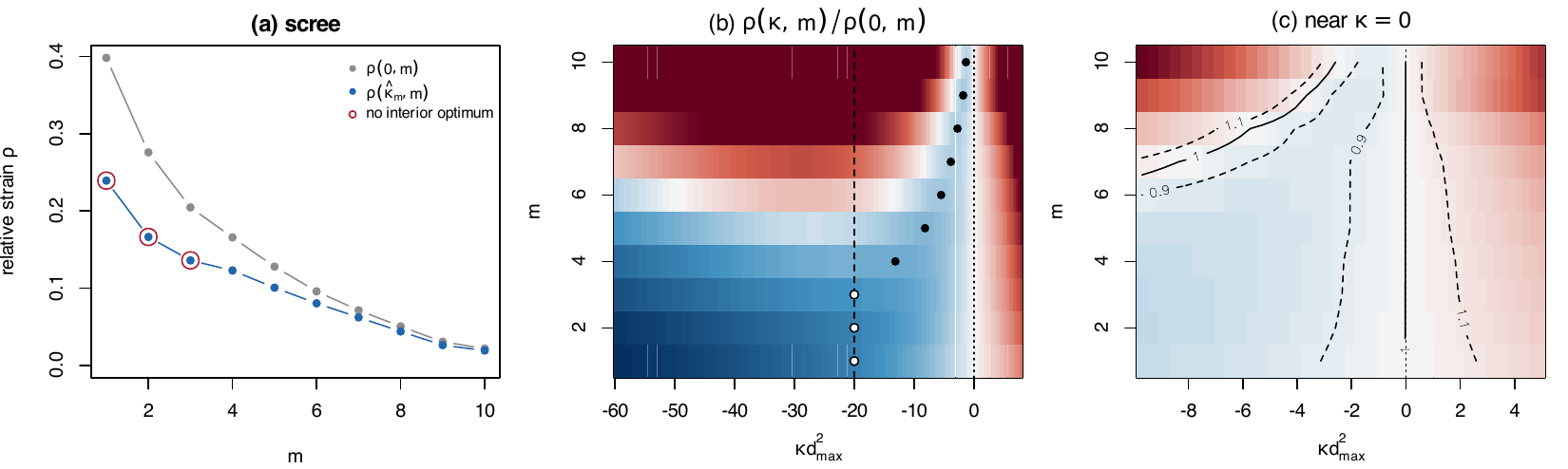}
\caption{Baboon chromosome medoid trees: curvature and dimension. (a) Curvature-adjusted scree $\rho(\hat\kappa_m,m)$ against the flat scree $\rho(0,m)$; circles mark dimensions with no interior optimum. (b) $\rho(\kappa,m)/\rho(0,m)$ over $(\kappa,m)$, with $\kappa$ shown as $\kappa d_{\max}^2$: blue where curvature improves  relative to $\kappa=0$, red where it is worse. Dots mark $\hat\kappa_m$. (c) The same ratio near in a smaller window.}
\label{fig:baboonscree}
\end{figure}

\begin{figure}[!htbp]
\centering
\safeincludegraphics[width=\textwidth]{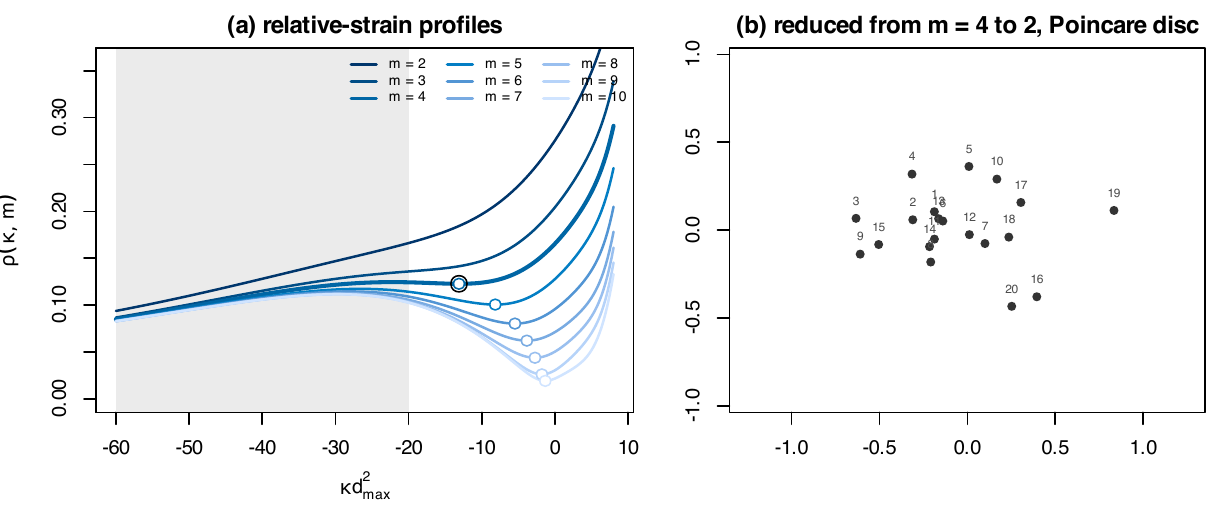}
\caption{Baboon chromosome medoid trees ($n=20$). (a) Relative-strain profiles $\rho(\kappa,m)$ for $m=2,\dots,10$ (darker for smaller $m$), against $\kappa d_{\max}^2$; open dots mark interior minima, the large circle that for $m=4$, and the shaded region lies outside the default window $\kappa\ge\kappa_-$. (b) Two-dimensional configuration, reduced from $m=4$ by two totally geodesic sections, in the Poincar\'e disc (central part shown); labels are chromosome numbers.}
\label{fig:application}
\end{figure}

The curvature score is positive for every $m$, and the profiles (Figures~\ref{fig:baboonscree} and~\ref{fig:application}(a)) show that negative curvature fits better than flat at every dimension, in line with BHV space being non-positively curved. We take $\hat m=4$, with a shallow interior minimum at $\hat\kappa d_{\max}^2=-13.1$, as working values. The cascade from $m=4$ to $m=2$ needs no offset and discards little ($1.5\%$ and $2.5\%$ at its two stages); the resulting plane (Figure~\ref{fig:application}(b)) separates the chromosomes by the two relationships on which their trees disagree.

\section{Discussion}
\label{sec:novelty}

We have proposed a single procedure that takes a matrix of pairwise distances to a low-dimensional representation in a space of constant curvature, with the curvature chosen from the data rather than fixed in advance. The relative-strain profile selects $\kappa$ and $m$; the embedding places the data on $M^{\hat m}_{\hat\kappa}$; and a cascade of totally geodesic or affine sections reduces the dimension, with an exact test, on the hyperbolic branch, of whether each affine offset is needed.


Spherical and hyperbolic spectral embeddings, including radius selection, are studied by \citet{wilson2014}, and Hydra provides strain-minimising hyperbolic embeddings \citep{kellerressel2020hydra}. Curvature is also learned by gradient methods in mixed-curvature representation learning \citep{gu2019mixed,bachmann2020ccgcn}. Closest to our setting, \citet{lubold2023} apply the same transform, $\kappa^{-1}\cos(\sqrt\kappa\,d_{ij})$, to a distance matrix estimated from cliques of a network.

Our relative strain is a profile in $\kappa$ that is continuous through $\kappa=0$ and is paired with a nested decompositions. 



The main novelty is that the flat geometry is a regular point of its first-order expansion and the fitted coordinates are continuous through $\kappa=0$, and the nested decomposition passes continuously into PCA. The affine extension adds sections whose curvature changes along the decompositions.

The relative strain $\rho$ has two limitations as a criterion. It degenerates at extreme negative curvature.
and the exact law of test for curvature change does not hold automatically on the sphere the signed geodesic distance is bounded and the Gaussian model is approximate.

\paragraph{Code and data availability.} R code implementing the methods of this paper (curvature scanning and selection, embedding, $\kappa$-PCA, affine sections and the cascade of Algorithm~\ref{alg:pipeline}, the offset test, and the simulations) is available from the authors on request. The baboon data were provided by the Deutsches Primatenzentrum (DPZ), are described by \citet{sorensen2023baboons}, and are available on request.

\section*{Acknowledgements}
The authors acknowledge a fruitful stay at the Hausdorff Research Institute for Mathematics in Bonn, supported by the Deutsche Forschungsgemeinschaft (DFG, German Research Foundation) under Germany's Excellence Strategy -- EXC-2047/1 -- 390685813.

This paper arose in close collaboration with ChatGPT, an AI assistant developed by OpenAI, and Claude, an AI assistant developed by Anthropic. The collaboration involved exploring proof strategies, refining arguments, locating references and drafting. Revision and writing of the final text have been done by the authors.

\appendix
\section{Proofs}\label{app:proofs}

\begin{proof}[Proof of Lemma~\ref{lem:cosines}]
For $\kappa>0$, $\ip{x}{y}_\kappa=\kappa^{-1}\cos(\sqrt\kappa\,d_\kappa)$. For $\kappa<0$,
\[ \ip{x}{y}_\kappa=-x^{(0)}y^{(0)}+\textstyle\sum_{i\ge1}x_iy_i=\kappa^{-1}\cosh(\sqrt{-\kappa}\,d_\kappa). \]
In both cases $\kappa\ip{x}{y}_\kappa=\Ck(d_\kappa)$.
\end{proof}

\begin{proof}[Proof of Theorem~\ref{thm:exact}]
In this proof $X=(x_1,\dots,x_n)$ has the points as columns, $X\in\R^{(m+1)\times n}$ ($\R^{m\times n}$ for $\kappa=0$), and $\bar x=\frac1nX\one$.

\emph{``$\Rightarrow$''.} Let $x_i\in M^m_\kappa$, $1\le i\le n$.

\emph{If $\kappa>0$}, then $d_\kappa(x_i,x_j)=\frac1{\sqrt\kappa}\arccos(\kappa x_i^\top x_j)$, so
\[
 d_\kappa(x_i,x_j)\le\frac{\pi}{\sqrt\kappa},\qquad
 \frac1\kappa\cos\Big(\sqrt\kappa\,\big(d_\kappa(x_i,x_j)\big)_{i,j=1}^n\Big)=X^\top X\succeq0,\qquad \operatorname{rank}(X)\le m+1 .
\]

\emph{If $\kappa=0$}, then, since $d_0(x_i,x_j)^2=\|x_i-x_j\|^2=\|x_i\|^2+\|x_j\|^2-2x_i^\top x_j$,
\begin{align*}
 \Big(P_n\big(d_0(x_i,x_j)^2\big)_{i,j=1}^nP_n\Big)_{\ell,k}
 &=d_0(x_\ell,x_k)^2-\frac1n\sum_{i=1}^nd_0(x_i,x_k)^2-\frac1n\sum_{j=1}^nd_0(x_\ell,x_j)^2+\frac1{n^2}\sum_{i,j=1}^nd_0(x_i,x_j)^2\\
 &=-2\big(x_\ell^\top x_k-x_\ell^\top\bar x-\bar x^\top x_k+\bar x^\top\bar x\big),
\end{align*}
so
\[
 -\frac12P_n\big(d_0(x_i,x_j)^2\big)_{i,j=1}^nP_n=\Big((x_\ell-\bar x)^\top(x_k-\bar x)\Big)_{\ell,k=1}^n\succeq0\quad\text{of rank}\le m .
\]

\emph{If $\kappa<0$}, then $d_\kappa(x_i,x_j)=\frac1{\sqrt{-\kappa}}\operatorname{arcosh}(\kappa\ip{x_i}{x_j}_L)$. Setting $\tilde X:=(\tilde x_1,\dots,\tilde x_n)$ and $X^{(0)}=(x_1^{(0)},\dots,x_n^{(0)})$, so that $\ip{x_i}{x_j}_L=\tilde x_i^\top\tilde x_j-x_i^{(0)}x_j^{(0)}$, $1\le i,j\le n$,
\[
 \frac1\kappa\cosh\Big(\sqrt{|\kappa|}\,\big(d_\kappa(x_i,x_j)\big)_{i,j=1}^n\Big)=\tilde X^\top\tilde X-X^{(0)\top}X^{(0)}=X^\top\eta X ,
\]
of trace $\lambda_0(\kappa)+\dots+\lambda_m(\kappa)=n/\kappa<0$. Hence there is at least one negative eigenvalue, $\lambda_0(\kappa)$ (w.l.o.g.), and all others are $\ge0$:
\begin{itemize}\setlength{\itemsep}{1pt}
 \item with the standard unit vectors $e_0,\dots,e_m$ of $\R^{m+1}$,
 \item $\eta=A-e_0e_0^\top$, where $A:=\sum_{j=1}^me_je_j^\top\succeq0$;
 \item if $\lambda_0,\lambda_1<0$ are eigenvalues of $X^\top\eta X=X^\top AX-X^\top e_0e_0^\top X$ with eigenvectors $u_0\perp u_1$,
 \item put $v:=X^\top e_0$ and pick $0\ne w:=c_0u_0+c_1u_1$ with $v\perp w$;
 \item then $w^\top X^\top\eta Xw=c_0^2\lambda_0+c_1^2\lambda_1<0$,
 \item but $w^\top X^\top\eta Xw=w^\top X^\top AXw-(v^\top w)^2=w^\top X^\top AXw\ge0$, a contradiction.
 \item Likewise, if $X^\top\eta X$ had $m+1$ positive eigenvalues, with orthonormal eigenvectors spanning $W$, $\dim W=m+1$, pick $0\neq w\in W$ with $Xw\perp e_1,\dots,e_m$ ($m$ linear conditions on $W$); then $Xw\in\R e_0$ and $w^\top X^\top\eta Xw=-(e_0^\top Xw)^2\le0$, contradicting $w^\top X^\top\eta Xw>0$. Hence at most $m$ eigenvalues are positive.
\end{itemize}

\emph{``$\Leftarrow$''.} For $\kappa\ne0$, by construction the diagonal entries of $\Gk(D)$ are $1/\kappa$.

\emph{If $\kappa=0$}, take a spectral decomposition $G_0(D)=U\Lambda U^\top$, $\Lambda\succeq0$, of rank $1\le r\le m$, and set
\[
 X:=\sqrt{\operatorname{diag}(\lambda_1,\dots,\lambda_r)}\,(u_1,\dots,u_r)^\top=(x_1,\dots,x_n),
\]
and reverse calculate $d_{ij}=d_0(x_i,x_j)$. Note that $\bar x=\frac1nX\one=0$, since $0=-\frac12P_nD^{(2)}P_n\one=G_0(D)\one=X^\top X\one$. Once again, $\R^r\hookrightarrow\R^m$ can be canonically and isometrically embedded.

\emph{If $\kappa<0$}, take a spectral decomposition $\Gk(D)=U\Lambda U^\top$, $U=(u_0,\dots,u_{n-1})\in O(n)$ and $\Lambda=\operatorname{diag}(\lambda_0,\dots,\lambda_{n-1})$ of rank $r+1\le n$, i.e.\ $\lambda_0<0$ and $\lambda_1\ge\dots\ge\lambda_r>0$ with $r\le m$, by hypothesis, and set
\[
 \tilde X:=\sqrt{\operatorname{diag}(\lambda_1,\dots,\lambda_r)}\,(u_1,\dots,u_r)^\top=(\tilde x_1,\dots,\tilde x_n),\qquad
 X^{(0)}:=(x_1^{(0)},\dots,x_n^{(0)})=\sqrt{|\lambda_0|}\,u_0^\top ,
\]
$x_i=(x_i^{(0)},\tilde x_i^\top)^\top\in M^r_\kappa$, $i=1,\dots,n$, and reverse calculate, yielding $d_{ij}=d_\kappa(x_i,x_j)$ for all $1\le i,j\le n$. As above, $M^r_\kappa\hookrightarrow M^m_\kappa$ can be canonically and isometrically embedded for all $m\ge r$, yielding the assertion.

\emph{If $\kappa>0$}, take a spectral decomposition $\Gk(D)=U\Lambda U^\top$, $U=(u_1,\dots,u_n)\in O(n)$ and $\Lambda=\operatorname{diag}(\lambda_1,\dots,\lambda_n)\succeq0$ of rank $r+1\le n$, i.e.\ $\lambda_1\ge\dots\ge\lambda_{r+1}>0$ with $r\le m$, by hypothesis, and set
\[
 X:=\sqrt{\operatorname{diag}(\lambda_1,\dots,\lambda_{r+1})}\,(u_1,\dots,u_{r+1})^\top=(x_1,\dots,x_n),\qquad x_i\in M^r_\kappa,\ i=1,\dots,n,
\]
and reverse calculate to obtain $\frac{\pi}{\sqrt\kappa}\ge d_{ij}=d_\kappa(x_i,x_j)$. Since $M^r_\kappa\hookrightarrow M^m_\kappa$ can be canonically and isometrically embedded for all $m\ge r$, the assertion follows.

Since realisability of $D$ is equivalent to exact matching of $\Gk(D)$ by a suitable $Y$, Corollary~\ref{cor:realisable} follows at once. 
\emph{Uniqueness.} For $\kappa=0$ this is classical. For $\kappa\neq0$, two such configurations $X,X'$ have the same Gram matrix $X\eta_\kappa X^\top=X'\eta_\kappa X'^\top$, so $x_i\mapsto x_i'$ extends linearly to an isometry between $\operatorname{span}\{x_i\}$ and $\operatorname{span}\{x_i'\}$. These spans are non-degenerate (for $\kappa<0$ they contain a timelike vector), so by Witt's extension theorem the map extends to a linear isometry $\Lambda$ of $(\R^{m+1},\ip{\cdot}{\cdot}_\kappa)$. For $\kappa<0$, $\Lambda$ maps $x_1$, in the upper cone, to $x_1'$, also in the upper cone, so it preserves the upper sheet. Hence $\Lambda$ restricts to an isometry of $M^m_\kappa$.
\end{proof}

\begin{proof}[Proof of Theorem~\ref{thm:cont}]
Multiply by $\kappa$. By \eqref{eq:Gunified}--\eqref{eq:Phi},
\[
 K(\kappa)=\kappa\,\Gk(D)=\one\one^\top+\kappa\Phi_\kappa,
 \qquad
 \Phi_\kappa=\Phi_0+\kappa\Phi_1+O(\kappa^2),\quad
 \Phi_0=-\tfrac12D^{(2)},\quad\Phi_1=\tfrac1{24}D^{(4)},
\]
 is a real symmetric matrix, entire in $\kappa$ through $\kappa=0$. By Rellich's theorem\footnote{\label{fn:rellich}Rellich's theorem \citep[Ch.~II, Thm.~6.1]{kato1995}: if $T(x)$ is an $n\times n$ matrix family, holomorphic in $x$ on a real interval and symmetric for real $x$, then its eigenvalues can be written, with multiplicity, as $n$ real-analytic functions $\lambda_1(x),\dots,\lambda_n(x)$ on the interval, and the corresponding eigenprojections, and hence a choice of orthonormal eigenvectors, are real-analytic too. 
 } 
$K(\kappa)$ has eigenvalues $\mu_j(\kappa)$ and orthonormal eigenvectors $u_j(\kappa)$, $j=0,\dots,n-1$, analytic in $\kappa$; as $\Gk=K/\kappa$ for $\kappa\ne0$, the $u_j(\kappa)$ are also the eigenvectors of $\Gk$, with eigenvalues $\lambda_j(\kappa)=\mu_j(\kappa)/\kappa$.

At $\kappa=0$, $K(0)=\one\one^\top$ has the eigenvalue $n$ on $e=\one/\sqrt n$ and the eigenvalue $0$, of multiplicity $n-1$, on $\one^\perp$. Let $j=0$ index that dominant vector for any $\kappa$ when $\kappa$ is near $0$. Then
\begin{equation}
 \lambda_0(\kappa)=\frac{\mu_0(\kappa)}{\kappa}=\frac n\kappa+O(1),
 \qquad
 \lambda_j(\kappa)=\frac{\mu_j(\kappa)}{\kappa}\quad(j\ge1),
 \label{eq:branches}
\end{equation}
and for $j\ge1$ since the eigen values are analytic, the singularity at $\kappa=0$ can be dealt with by stydying the behavior of $\lambda_j(\kappa)$ as $\kappa \to 0$. We need in our proof to evaluate $\lambda_j(0)$ and $\lambda_j'(0)$, using l'H\^opital's rule:
\begin{equation}
 \lambda_j(0)=\lim_{\kappa\to0}\frac{\mu_j(\kappa)}{\kappa}=\mu_j'(0),
 \qquad
 \lambda_j'(0)=\lim_{\kappa\to0}\frac{\kappa\mu_j'(\kappa)-\mu_j(\kappa)}{\kappa^2}=\lim_{\kappa\to0}\frac{\kappa\mu_j''(\kappa)}{2\kappa}=\tfrac12\mu_j''(0).
 \label{eq:lhopital}
\end{equation}
So only derivatives of the eigenvalues  and vectors of $K=K(\kappa)$ are needed. The first is given by the Hellmann--Feynman formula\footnote{\label{fn:hf}For an analytic symmetric family $K$ with analytic eigenpair $Ku_j=\mu_ju_j$, $u_j^\top u_j=1$ (Rellich), differentiate $\mu_j=u_j^\top Ku_j$: $\mu_j'=u_j^\top K'u_j+2u_j'^\top Ku_j=u_j^\top K'u_j+2\mu_j\,u_j^\top u_j'=u_j^\top K'u_j$, since $u_j^\top u_j=1$ gives $u_j^\top u_j'=0$. Only the derivative of the middle factor survives. The derivation needs only the analytic eigenpairs given by Rellich's theorem, so it also holds through repeated eigenvalues such as the eigenvalue $0$ of $K(0)$. The second derivative is not of this form: differentiating $\mu_j'=u_j^\top K'u_j$ by the product rule leaves the eigenvector derivative in, $\mu_j''=u_j^\top K''u_j+2u_j^\top K'u_j'$.}, and the second follows from standard
 product rule:
\begin{equation}
 \mu_j'=u_j^\top K'u_j,\qquad \mu_j''=u_j^\top K''u_j+2\,u_j^\top K'u_j',
 \qquad K'(0)=\Phi_0,\quad K''(0)=2\Phi_1 .
 \label{eq:hfK}
\end{equation}

In order to establish part (i), let us fix $j\ge1$ and write $u=u_j(0)$, $u'=u_j'(0)$. 
Clearly since such $u_j$ is orthogonal to $e$, we have $u\in\one^\perp$ i.e. $P_nu=u$. The
terms of order $\kappa$ in $Ku=\mu_ju$ (i.e. constat terms after differentiating both sides) are
\begin{equation}
 \one\one^\top u'+\Phi_0u=\mu_j'(0)\,u . \label{eq:order1}
\end{equation}
Multiplying on the left by $P_n$, with $P_n\one=0$ we have $P_n\Phi_0u= P_n\Phi_0P_nu=\mu_j'(0)\,u$ and as  $P_n\Phi_0P_n=B$, gives $Bu=\mu_j'(0)\,u=\lambda_j(0)\,u$: the limits $\lambda_j(0)$ are the eigenvalues $\lambda_j$ of $B$ on $\one^\perp$, and $u_j(0)=u_j$, the corresponding eigenvector. As part (i) states.  

\emph{Proof of (ii).}

For establishing now $\lambda_j'(0)$ needed for part (ii) we need $u'$ which depends on its projection on $e$. 
Multiplying \eqref{eq:order1} on the left by $e^\top$ instead gives just that,
\[
 e^\top u'=-\frac{e^\top\Phi_0u}{n}.
\]
and we are splitting in the corresponding orthogonal parts $u'=(e^\top u')\,e+P_nu'$ using $I_n=P_n+ee^\top$. 

For $\lambda_j'(0)=\frac12\mu_j''(0)$ the first term of \eqref{eq:hfK} is $u^\top K''(0)u=u^\top 2\Phi_1u=2\,u^\top\Phi_1u$. The second term is $2\,u^\top K'u'=2\,u^\top\Phi_0u'$, which we evaluate as
\[
u^\top\Phi_0u'=u^\top\Phi_0\big((e^\top u')\,e+P_nu'\big)=(e^\top u')\,u^\top\Phi_0e+u^\top\Phi_0P_nu'=
-\frac{(e^\top\Phi_0u)^2}{n}+0
\]
the first term by the expression above for $e^\top u'$, and the second by $$u^\top\Phi_0P_nu'=(P_n\Phi_0P_nu)^\top u'=\lambda_j\,u^\top u'=0.$$
Hence
\begin{equation}
 \lambda_j'(0)=u^\top\Phi_1u-\frac{(e^\top\Phi_0u)^2}{n}
 =u^\top\Big(\frac{D^{(4)}}{24}-\frac{(D^{(2)}\one)(D^{(2)}\one)^\top}{4n^2}\Big)u=u_j^\top Eu_j .  
 \label{eq:lamprime}
\end{equation}
as  $\Phi_0e=-D^{(2)}\one/(2\sqrt n)$. In the steps above $u$ stood for $u_j$ at $\kappa=0$.
We can evaluate similarly eigenvalue $\lambda_j(\kappa)$, $j\ge1$, and its derivative at $\kappa=0$ by the same formula \eqref{eq:lamprime}.


 By \eqref{eq:closedL}, $T(\kappa)^2=\sum_{j\ge1}\lambda_j(\kappa)^2$, which counts for all but the first the eigenvalues of $G_\kappa$ is then analytical in a neighborhood of $0$ and with derivative $2\sum_{j\ge1}\lambda_ju_j^\top Eu_j=2\tr(BE)$ at $0$ by \eqref{eq:lamprime}. 
 
For a fixed $m$ we assume that $\lambda_m>\max(\lambda_{m+1},0)$, 
%
so $L(\kappa,m)^2=\sum_{j>m}\lambda_j(\kappa)^2$ near $0$, with derivative $2\sum_{j>m}\lambda_ju_j^\top Eu_j=2\tr(B_{>m}E)$. This gives \eqref{eq:L2exp}--\eqref{eq:T2exp}, and \eqref{eq:score} follows by the quotient rule, since $T(0)=\lVert B\rVert_F>0$.
\end{proof}

\begin{proof}[Proof of Proposition~\ref{prop:degenerate}]
\begin{itemize}[leftmargin=*]
\item \emph{Normalisation.} As $\rho$ depends only on $\kappa D^{(2)}$, assume $\max_{ij}d_{ij}=1$, attained only at $\{k,l\}$. Let $\Pi_{kl}=\Pi_{lk}=1$ and $\Pi_{ij}=0$ otherwise, and $c(\kappa)=2|\kappa|e^{-\sqrt{|\kappa|}}>0$.
\item \emph{Limit.} Entrywise $c(\kappa)\kappa^{-1}\cosh(\sqrt{|\kappa|}\,d_{ij})=-e^{\sqrt{|\kappa|}(d_{ij}-1)}\big(1+e^{-2\sqrt{|\kappa|}d_{ij}}\big)$, so \[c(\kappa)\Gk(D)\to-\Pi.\]Since $\rho$ is unchanged by the factor $c(\kappa)$ and continuous in the matrix ($L$ and $T$ are distances to closed cones), $\rho(\kappa,m)$ tends to the relative strain of $-\Pi$.
\item \emph{The limit is $0$.} $-\Pi$ has the eigenvalues $\pm1$ and $n-2$ zeros, so $i_\pm(-\Pi)=1$: for $m\ge1$ it is representable as $X\eta_\kappa X^\top$ with $X\in\R^{n\times(m+1)}$, so $L=0$ while $T=1$.\qedhere
\end{itemize}
\end{proof}

\begin{proof}[Proof of Lemma~\ref{lem:tg}]
(a) Let $Q_\nu(x)=x-2\ip{x}{\nu}_\kappa\nu$ be the reflection in $\nu$ with respect to $\ip{\cdot}{\cdot}_\kappa$\footnote{\label{fn:refl}For a symmetric non-degenerate bilinear form $\langle\cdot,\cdot\rangle$ and a vector $w$ with $\langle w,w\rangle\neq0$, the reflection in $w$ is $x\mapsto x-2\langle x,w\rangle w/\langle w,w\rangle$. It fixes $w^\perp$, maps $w$ to $-w$, and preserves $\langle\cdot,\cdot\rangle$. With the Euclidean inner product of $\R^n$ it is the Householder matrix $I-2ww^\top/w^\top w$, which is orthogonal and symmetric. With $\ip{\cdot}{\cdot}_\kappa$ on $\R^{m+1}$ it preserves $\ip{\cdot}{\cdot}_\kappa$ but, for $\kappa<0$, is not orthogonal in the Euclidean sense.}. Since $\ip{\nu}{\nu}_\kappa=1$,
$\ip{Q_\nu x}{Q_\nu y}_\kappa=\ip{x}{y}_\kappa-4\ip{x}{\nu}_\kappa\ip{\nu}{y}_\kappa+4\ip{x}{\nu}_\kappa\ip{y}{\nu}_\kappa\ip{\nu}{\nu}_\kappa=\ip{x}{y}_\kappa$,
so $Q_\nu$ preserves $\ip{\cdot}{\cdot}_\kappa$ and is an isometry of $M^m_\kappa$. For $\kappa<0$ it also preserves the sheet $x^{(0)}>0$, as $\nu$ is spacelike. Its fixed set on $M^m_\kappa$ is $\Sigma_\nu$.

Let $p\in\Sigma_\nu$. The tangent directions at $p$ are $T_pM^m_\kappa=p^\perp$, and those tangent to $\Sigma_\nu$ are the ones orthogonal to both $p$ and $\nu$,
\[
 T_p\Sigma_\nu=p^\perp\cap\nu^\perp=\{\xi:\ip{\xi}{p}_\kappa=\ip{\xi}{\nu}_\kappa=0\}.
\]
$Q_\nu \xi =\xi $  as well so the tangent subspace above is still invariant under $Q_\nu$.

 
The geodesic as a linear span of two components $p$ and $\xi$: $\gamma(t)=\Ck(t)p+\Sk(t)\xi$ of \eqref{eq:geodesic} is also invariant under $Q_\nu$. 

So $\gamma\subset\mathrm{Fix}(Q_\nu)\cap M^m_\kappa=\Sigma_\nu$, and $\Sigma_\nu$ is totally geodesic. 

Finally, $\nu^\perp$ is a nondegenerate hyperplane, of signature $I_m$ ($\kappa>0$) or $(m-1,1)$ ($\kappa<0$), so $\Sigma_\nu=\{x\in\nu^\perp:\ip{x}{x}_\kappa=1/\kappa\}$ is a copy of $M^{m-1}_\kappa$.


(b) From the definition of the geodesic curves (both for spheres and hyperboloids) \emph{the geodesic $\gamma$ of $M^m_\kappa$ with $\gamma(0)=p$, $\dot\gamma(0)=\xi \neq0$}   lies in $\mathrm{span}(p,\xi)$. And the collection of these generate the whole $M^m_\kappa$ or $M^{m-1}_\kappa$ for a given orthogonal constraint related to some $\nu$ so that $V=T_p\Sigma\subset p^\perp \cap \nu^\perp$ with $\dim V=m-1$.

 
\end{proof}

\begin{proof}[Proof of Proposition~\ref{prop:umbilic}]
For $y\in\Sigma_0$, the relations $\ip{y}{\nu}_\kappa=0$, $\ip{y}{y}_\kappa=1/\kappa$, and $a_c=1-\kappa c^2$ give
\[
 \ip{\psi_c(y)}{\nu}_\kappa=c,
 \qquad
 \ip{\psi_c(y)}{\psi_c(y)}_\kappa
 =\frac{a_c}{\kappa}+c^2=\frac1\kappa.
\]
Thus $\psi_c$ maps into $\Sigma_{\nu,c}$. Conversely, if $x\in\Sigma_{\nu,c}$, then
\[
 \psi_c^{-1}(x)=\frac{x-c\nu}{\sqrt{a_c}}
\] 
lies in $\Sigma_0$, so $\psi_c$ is a diffeomorphism. Its differential is easy to compute. For a curve $y(t)$ in $\Sigma_0$ with $y(0)=y$, $\dot y(0)=Y$, we have $\psi_c(y(t))=\sqrt{a_c}\,y(t)+c\nu$, so
\[
 d\psi_c(Y)=\sqrt{a_c}\,Y ,\qquad Y\in T_y\Sigma_0=y^\perp\cap\nu^\perp .
\]
Hence, for $Y,Z\in T_y\Sigma_0$, the induced metric is
\[
 (\psi_c^*g_{\Sigma_{\nu,c}})_y(Y,Z)
 =\ip{d\psi_c(Y)}{d\psi_c(Z)}_\kappa
 =\ip{\sqrt{a_c}\,Y}{\sqrt{a_c}\,Z}_\kappa
 =a_cg_{\Sigma_0}(Y,Z).
\]
This proves \eqref{eq:metricrescale} (Figure~\ref{fig:rescale}). Since $\Sigma_0$ is totally geodesic and has curvature $\kappa$, rescaling its metric by $a_c$ divides its curvature parameter by $a_c$, giving \eqref{eq:kappaprime}.
\end{proof}

\begin{proof}[Proof of Proposition~\ref{prop:affproj}]
(i) Split $x=h\nu+x_\perp$ with $x_\perp\in\nu^\perp$, the numerator of \eqref{eq:proj}; then $\ip{x_\perp}{x_\perp}_\kappa=1/\kappa-h^2$, and $\ip{x}{q}_\kappa=\ip{x_\perp}{q}_\kappa$ for every $q\in\Sigma_\nu$. By Lemma~\ref{lem:cosines},
\[
 \Ck\big(d_\kappa(x,q)\big)=\kappa\,\ip{x_\perp}{q}_\kappa ,\qquad q\in\Sigma_\nu .
\]
For $\kappa>0$, $\ip{\cdot}{\cdot}_\kappa$ is Euclidean and $|q|=\kappa^{-1/2}$, so by Cauchy--Schwarz $\cos(\sqrt\kappa\,d_\kappa(x,q))\le\kappa|x_\perp||q|=\sqrt{1-\kappa h^2}$. For $\kappa<0$, $x_\perp$ and $q$ 
the reversed Cauchy--Schwarz inequality $-\ip{x_\perp}{q}_\kappa\ge\sqrt{\ip{x_\perp}{x_\perp}_\kappa\ip{q}{q}_\kappa}$ gives $\cosh(\sqrt{-\kappa}\,d_\kappa(x,q))\ge\sqrt{1-\kappa h^2}$. In both cases equality holds iff $q$ is a positive multiple of $x_\perp$, i.e.\ $q=x_\perp/\sqrt{1-\kappa h^2}=\pi_\nu(x)$.
 The unique nearest point of $\Sigma_\nu$, and $t=d_\kappa(x,\Sigma_\nu)$ satisfies $\Ck(t)=\sqrt{1-\kappa h^2}$; by \eqref{eq:pythag}.

(ii) Put $t=\Skinv(h)$, $t_0=\Skinv(c)$, and $y=\pi_\nu(x)$. By \eqref{eq:proj},
\[
 y=\frac{x-h\nu}{\sqrt{1-\kappa h^2}},
 \qquad
 x=\Ck(t)y+\Sk(t)\nu.
\]
The curve $u\mapsto \Ck(u)y+\Sk(u)\nu$ is a unit-speed geodesic orthogonal to $\Sigma_\nu$, so replacing $t$ by $t_0$ gives the nearest point and the distance formula. Its point at level $t_0$ is
\[
 \Ck(t_0)\pi_\nu(x)+\Sk(t_0)\nu
 =\sqrt{1-\kappa c^2}\;\pi_\nu(x)+c\nu,
\]
which proves the projection formula.
\end{proof}

\begin{proof}[Proof of Proposition~\ref{prop:affine}]
(i) For fixed $\nu$, $F_{\mathrm{aff}}$ is quadratic in $c$, minimised at the mean $c^\ast(\nu)=\ip{\bar x}{\nu}_\kappa$ of the $\ip{x_i}{\nu}_\kappa$; substituting gives
$F_{\mathrm{aff}}(\nu,c^\ast(\nu))=\sum_i\ip{x_i-\bar x}{\nu}_\kappa^2=\nu^\top\eta_\kappa S\eta_\kappa\,\nu$.

(ii) Write $G(\nu)=\nu^\top\eta_\kappa S\eta_\kappa\nu$. We change coordinates by an isometry of $\ip{\cdot}{\cdot}_\kappa$ that diagonalises $S$. For $\kappa>0$, $\eta_\kappa=I_{m+1}$ and this is the orthogonal diagonalisation of $S$: in the eigenbasis, $G=\sum_j\theta_jw_j^2$ on $|w|=1$, minimised by the eigenvector of the smallest eigenvalue. Let $\kappa<0$. If $S\eta_\kappa p=\theta p$, multiplying by $p^\top\eta_\kappa$ gives
\[
 (\eta_\kappa p)^\top S(\eta_\kappa p)=\theta\,\ip{p}{p}_\kappa ,
\]
whose left side is positive, so $\theta$ and $\ip{p}{p}_\kappa$ have the same sign. As $S\eta_\kappa$ is similar to $S^{1/2}\eta_\kappa S^{1/2}$, which has the inertia of $\eta_\kappa$, there are one negative eigenvalue $\theta_0$, with a timelike eigenvector $p_0$, and $m$ positive ones $\theta_1\le\dots\le\theta_m$, with spacelike eigenvectors $p_1,\dots,p_m$. Eigenvectors of distinct eigenvalues are $\ip{\cdot}{\cdot}_\kappa$-orthogonal, since $\theta_i\ip{p_i}{p_j}_\kappa=(\eta_\kappa p_i)^\top S(\eta_\kappa p_j)=\theta_j\ip{p_i}{p_j}_\kappa$. Normalising $\ip{p_0}{p_0}_\kappa=-1$ and $\ip{p_j}{p_j}_\kappa=1$, the matrix $P=[p_0,\dots,p_m]$ satisfies $P^\top\eta_\kappa P=\eta_\kappa$: it is an isometry of $\ip{\cdot}{\cdot}_\kappa$, and
\[
 P^\top\eta_\kappa S\eta_\kappa P=\operatorname{diag}(|\theta_0|,\theta_1,\dots,\theta_m).
\]
In the coordinates $\nu=Pw$ the constraint and the objective become
\[
 \ip{\nu}{\nu}_\kappa=-w_0^2+\sum_{j=1}^mw_j^2=1,\qquad
 G=|\theta_0|\,w_0^2+\sum_{j=1}^m\theta_jw_j^2\ \ge\ \theta_1\sum_{j=1}^mw_j^2=\theta_1(1+w_0^2)\ \ge\ \theta_1 ,
\]
with equality if and only if $w_0=0$ and $w$ is supported on the eigenvalue $\theta_1$. Hence the minimum is $\hat\theta=\theta_1$, the smallest positive eigenvalue, attained at $\hat\nu=p_1$; the timelike $p_0$ cannot be normalised to $\ip{\nu}{\nu}_\kappa=1$ and is excluded.
\end{proof}

\begin{proof}[Proof of Proposition~\ref{prop:kpca}]
(i) is Proposition~\ref{prop:affproj}(i) where we summed over the data and collected as $X$. (ii) is the proof of Proposition~\ref{prop:affine}(ii) with $W=X^\top X$. (iii) The cross terms of $\sum_i x_ix_i^\top$ about $\bar x$ contain $\sum_i(x_i-\bar x)=0$; contracting with $\eta_\kappa\nu$ and using Proposition~\ref{prop:affine}(i) gives the second identity.
\end{proof}

\begin{proof}[Proof of Proposition~\ref{prop:offsettest}]
$c^\ast$ corresponds to $\bar t$ by \eqref{eq:offset}, so the stated identity is the usual sum-of-squares decomposition of $\{t_i\}$ about its mean.
 Under $H_0$, $\bar t/(s_t/\sqrt n)\sim t_{n-1}$ is the classical one-sample $t$-statistic, $s_t^2=\sum_i(t_i-\bar t)^2/(n-1)$, and its square is $F_{1,n-1}$ by definition; substituting $F_{\mathrm{ex}}(\nu,c^\ast)=(n-1)s_t^2$ and $n\bar t^2=F_{\mathrm{ex}}(\nu,0)-F_{\mathrm{ex}}(\nu,c^\ast)$ gives \eqref{eq:offsettest}.
\end{proof}


\begin{thebibliography}{99}
\bibitem[Bachmann et~al.(2020)]{bachmann2020ccgcn} G.~Bachmann, G.~B\'ecigneul, O.-E. Ganea, Constant curvature graph convolutional networks, \emph{ICML}, PMLR 119 (2020); arXiv:1911.05076.
\bibitem[Begelfor and Werman(2005)]{begelfor2005} E.~Begelfor, M.~Werman, The world is not always flat or learning curved manifolds, Technical report, School of Engineering and Computer Science, Hebrew University of Jerusalem (2005).
\bibitem[Billera et~al.(2001)]{billera2001} L.~J. Billera, S.~P. Holmes, K.~Vogtmann, Geometry of the space of phylogenetic trees, \emph{Adv. Appl. Math.} 27(4) (2001) 733--767.
\bibitem[Blumenthal(1953)]{blumenthal1953} L.~M. Blumenthal, \emph{Theory and Applications of Distance Geometry}, Clarendon Press, Oxford (1953).
\bibitem[Burago et~al.(2001)]{burago2001} D.~Burago, Y.~Burago, S.~Ivanov, \emph{A Course in Metric Geometry}, Graduate Studies in Mathematics 33, AMS (2001).
\bibitem[Chami et~al.(2021)]{chami2021horopca} I.~Chami, A.~Gu, D.~P. Nguyen, C.~R\'e, HoroPCA: hyperbolic dimensionality reduction via horospherical projections, \emph{ICML}, PMLR 139 (2021).
\bibitem[Eltzner et~al.(2018)]{eltzner2018torus} B.~Eltzner, S.~Huckemann, K.~V. Mardia, Torus principal component analysis with applications to RNA structure, \emph{Ann. Appl. Stat.} 12(2) (2018) 1332--1359.
\bibitem[Fan et~al.(2022)]{fan2022nested} X.~Fan, C.-H.~Yang, B.~C.~Vemuri, Nested hyperbolic spaces for dimensionality reduction and hyperbolic NN design, \emph{Proc. IEEE/CVF Conf. Computer Vision and Pattern Recognition (CVPR)} (2022) 356--365.
\bibitem[Gower(1966)]{gower1966} J.~C. Gower, Some distance properties of latent root and vector methods used in multivariate analysis, \emph{Biometrika} 53 (1966) 325--338.
\bibitem[Gu et~al.(2019)]{gu2019mixed} A.~Gu, F.~Sala, B.~Gunel, C.~R\'e, Learning mixed-curvature representations in product spaces, \emph{ICLR} (2019).
\bibitem[Horn and Johnson(2013)]{hornjohnson2013} R.~A. Horn, C.~R. Johnson, \emph{Matrix Analysis}, 2nd ed., Cambridge University Press (2013).
\bibitem[Jung et~al.(2012)]{jung2012pns} S.~Jung, I.~L. Dryden, J.~S. Marron, Analysis of principal nested spheres, \emph{Biometrika} 99(3) (2012) 551--568.
\bibitem[Kato(1995)]{kato1995} T.~Kato, \emph{Perturbation Theory for Linear Operators}, Springer (reprint 1995).
\bibitem[Keller-Ressel and Nargang(2020)]{kellerressel2020hydra} M.~Keller-Ressel, S.~Nargang, Hydra: a method for strain-minimizing hyperbolic embedding of network- and distance-based data, \emph{J. Complex Netw.} 8(1) (2020) cnaa002.
\bibitem[Lawson and Hanson(1974)]{lawson1974} C.~L. Lawson, R.~J. Hanson, \emph{Solving Least Squares Problems}, Prentice-Hall (1974).
\bibitem[Keller-Ressel and Nargang(2019)]{kellerressel2020hydraR} M.~Keller-Ressel, S.~Nargang, \texttt{hydra}: hyperbolic embedding, R package version 0.1.0, CRAN (2019).
\bibitem[Lammers et~al.(2024)]{lammers2024} L.~Lammers, T.~M.~W. Nye, S.~F. Huckemann, Statistics for phylogenetic trees in the presence of stickiness, arXiv:2407.03977 (2024).
\bibitem[Lubold et~al.(2023)]{lubold2023} S.~Lubold, A.~G. Chandrasekhar, T.~H. McCormick, Identifying the latent space geometry of network models through analysis of curvature, \emph{J. R. Stat. Soc. B} 85(2) (2023) 240--292, doi:10.1093/jrsssb/qkad002; arXiv:2012.10559.
\bibitem[Mardia et~al.(2024)]{mardia2024} K.~V. Mardia, J.~T. Kent, C.~C. Taylor, \emph{Multivariate Analysis}, 2nd ed., Wiley (2024).
\bibitem[Sala et~al.(2018)]{sala2018} F.~Sala, C.~De~Sa, A.~Gu, C.~R\'e, Representation tradeoffs for hyperbolic embeddings, \emph{ICML}, PMLR 80 (2018).
\bibitem[Sarkar(2011)]{sarkar2011} R.~Sarkar, Low distortion Delaunay embedding of trees in hyperbolic plane, \emph{Graph Drawing}, LNCS 7034 (2011) 355--366.
\bibitem[Schoenberg(1935)]{schoenberg1935} I.~J. Schoenberg, Remarks to Maurice Fr\'echet's article ``Sur la d\'efinition axiomatique d'une classe d'espaces distanci\'es vectoriellement applicable sur l'espace de Hilbert'', \emph{Ann. of Math.} 36 (1935) 724--732.
\bibitem[Schoenberg(1942)]{schoenberg1942} I.~J. Schoenberg, Positive definite functions on spheres, \emph{Duke Math. J.} 9 (1942) 96--108.
\bibitem[Su and Yao(2025)]{su2025nested} J.~Su, Z.~Yao, Principal decomposition with nested submanifolds, arXiv:2502.10010 (2025).
\bibitem[S{\o}rensen et~al.(2023)]{sorensen2023baboons} E.~F. S{\o}rensen, R.~A. Harris, L.~Zhang, et al., Genome-wide coancestry reveals details of ancient and recent male-driven reticulation in baboons, \emph{Science} 380(6648) (2023) eabn8153.
\bibitem[Tabaghi and Dokmani\'c(2020)]{tabaghi2020hdm} P.~Tabaghi, I.~Dokmani\'c, Hyperbolic distance matrices, \emph{KDD} (2020) 1728--1738.
\bibitem[Tabaghi et~al.(2024)]{tabaghi2024sfpca} P.~Tabaghi, M.~Khanzadeh, Y.~Wang, S.~Mirarab, Principal component analysis in space forms, \emph{IEEE Trans. Signal Process.} 72 (2024); arXiv:2301.02750.
\bibitem[Takane et~al.(1977)]{takane1977} Y.~Takane, F.~W. Young, J.~de~Leeuw, Nonmetric individual differences multidimensional scaling: an alternating least squares method with optimal scaling features, \emph{Psychometrika} 42 (1977) 7--67.
\bibitem[Torgerson(1958)]{torgerson1958} W.~S. Torgerson, \emph{Theory and Methods of Scaling}, Wiley (1958).
\bibitem[Wilson et~al.(2014)]{wilson2014} R.~C. Wilson, E.~R. Hancock, E.~P\c{e}kalska, R.~P.~W. Duin, Spherical and hyperbolic embeddings of data, \emph{IEEE Trans. Pattern Anal. Mach. Intell.} 36(11) (2014) 2255--2269.
\bibitem[Young and Householder(1938)]{youngHouseholder1938} G.~Young, A.~S. Householder, Discussion of a set of points in terms of their mutual distances, \emph{Psychometrika} 3 (1938) 19--22.
\bibitem[Zoubouloglou et~al.(2023)]{zoubouloglou2023stpca} P.~Zoubouloglou, E.~Garc\'ia-Portugu\'es, J.~S. Marron, Scaled torus principal component analysis, \emph{J. Comput. Graph. Statist.} 32(3) (2023) 1024--1035; arXiv:2110.04758.
\end{thebibliography}
\end{document}